\documentclass[11pt,reqno]{amsart}
\usepackage{amsmath,amssymb,amsthm,mathtools}
\usepackage[margin=1.1in]{geometry}
\usepackage{booktabs}
\usepackage[colorlinks=true,linkcolor=blue!50!black,citecolor=blue!50!black,urlcolor=blue!50!black]{hyperref}
\usepackage{xcolor}

\newtheorem{theorem}{Theorem}[section]
\newtheorem{lemma}[theorem]{Lemma}
\newtheorem{proposition}[theorem]{Proposition}
\newtheorem{corollary}[theorem]{Corollary}
\theoremstyle{definition}
\newtheorem{definition}[theorem]{Definition}
\newtheorem{example}[theorem]{Example}
\newtheorem{problem}[theorem]{Problem}
\newtheorem{question}[theorem]{Question}
\theoremstyle{remark}
\newtheorem{remark}[theorem]{Remark}
\numberwithin{equation}{section}

\DeclareMathOperator{\Res}{Res}
\newcommand{\Sym}{\mathfrak{S}}
\newcommand{\Cyc}{\mathcal{C}}
\newcommand{\cC}{\mathcal{C}}
\newcommand{\eps}{\varepsilon}
\newcommand{\PP}{\mathbb{P}}
\newcommand{\E}{\mathbb{E}}
\newcommand{\Z}{\mathbb{Z}}
\newcommand{\Q}{\mathbb{Q}}
\newcommand{\cA}{\mathcal{A}}
\newcommand{\cB}{\mathcal{B}}
\newcommand{\cD}{\mathcal{D}}
\newcommand{\cO}{\mathcal{O}}
\newcommand{\cT}{\mathcal{T}}
\newcommand{\cQ}{\mathcal{Q}}
\newcommand{\cyc}{\operatorname{cyc}}
\newcommand{\type}{\operatorname{type}}
\newcommand{\supp}{\operatorname{supp}}
\newcommand{\Rr}{\operatorname{R}}
\newcommand{\Osc}{\operatorname{Osc}}
\newcommand{\one}{\mathbf 1}
\newcommand{\rf}[2]{{#1}^{\overline{#2}}}

\title[Separation probabilities for products of two random cycles]{Separation
probabilities for products\\ of two random cycles}

\author{Aryan Desai}
\email{aryan545@icloud.com}


\begin{document}

\begin{abstract}
Let $\sigma$ and $\tau$ be independent uniformly random cycles of the same length
in the symmetric group $\Sym_n$, and let $\pi=\sigma\tau$. We study how the cycles
of $\pi$ distribute a fixed set of marked points, and how this depends on $n$.

For two $n$-cycles, let $f_\alpha(n)$ be the probability that $\pi$ strongly
separates a composition $\alpha=(a_1,\dots,a_s)$ of $k$. F\'eray and Rattan showed
that $f_\alpha$ is a rational function of $n$ on each parity class, noting that
their fractions are not reduced. We determine the reduced form. In the variable
$\theta=n(n+1)$ the denominator is a product of factors $\theta-J(J+1)$, and the
factor indexed by $J$ survives only if $J\not\equiv n\pmod 2$. The mechanism is the
reflection $x\mapsto1-x$ in an integral formula of Boccara, which implements the
sign character. The residues depend on $\alpha$ only through the law of a sum of
independent discrete uniform variables; they vanish for $J<s-1$, the two lowest
have opposite signs, and the first ones that can vanish do so exactly when
$\sum_ia_i^2$ equals an explicit quadratic in $k$.

For two $k$-cycles with $k$ fixed there is no such dependence on parity: for
every reduced cycle type $\rho$, $(n)_k\,\PP[\pi\in C_\rho]$ is a polynomial in $n$
of degree at most $k$, and the marked-point probabilities behave likewise. The
proof localises the problem onto the overlap of the two supports, where $\pi$ is
governed by a product of two full cycles together with two independent insertion
maps, and leads to closed formulas in which every ingredient is a binomial
coefficient. Finally we locate the transition between the two regimes: all the
parity dependence is carried by the kernel $\E[(-1)^{|\supp\sigma\cap\supp\tau|}]$,
which equals $(-1)^n(e^{-2\lambda}+o(1))$ when $(n-k)^2/n\to\lambda$.
\end{abstract}

\maketitle
\tableofcontents

\section{Introduction}\label{sec:intro}

Let $\sigma$ and $\tau$ be independent and uniformly distributed on the set of
cycles of a fixed length in the symmetric group $\Sym_n$, and let $\pi=\sigma\tau$,
where $\pi(x)=\sigma(\tau(x))$. Nothing depends on this convention, since
$\tau\sigma=\sigma^{-1}(\sigma\tau)\sigma$ is conjugate to $\sigma\tau$ and the pair
$(\sigma,\tau)$ is exchangeable in law. This paper studies how the cycles of $\pi$
distribute a fixed set of marked points. Regarding $\{1,\dots,K\}\subseteq[n]$ as
marked, the cycles of $\pi$ induce a set partition $\Rr(\pi)$ of $\{1,\dots,K\}$,
and for a set partition $\Pi$ of $\{1,\dots,K\}$ we write
\[
  G(\Pi):=\PP\bigl[\Rr(\pi)=\Pi\bigr],\qquad F(\Pi):=\PP\bigl[\Pi\le\Rr(\pi)\bigr],
\]
the latter event being that every block of $\Pi$ lies inside a single cycle of
$\pi$, with distinct blocks free to coincide or not. We ask how these
probabilities, and the law of the cycle type of $\pi$, depend on $n$. There are
two regimes. When both factors are $n$-cycles, the probabilities are rational
functions of $n$ on each parity class of $n$, and the two classes are genuinely
different; we determine the reduced form of these functions
(Theorem~\ref{thm:main}) and study its residues. When the two cycles have a fixed
length $k$, no residue class of $n$ is distinguished (Theorems~\ref{kc:thm:poly}
and~\ref{kc:thm:marked}), and the parity dependence of the full-cycle case returns
only when $n-k$ is of order $\sqrt n$ (Theorem~\ref{kc:thm:kernel}).

\subsection{Two full cycles}\label{sec:introfull}

In this subsection and in Part~1, $\sigma$ and $\tau$ are uniform on the set
$\Cyc_n\subset\Sym_n$ of $n$-cycles. Fix a composition $\alpha=(a_1,\dots,a_s)$ of
$k\le n$, written $\alpha\vDash k$, and cut $[k]=\{1,\dots,k\}$ into consecutive
blocks $B_1,\dots,B_s$ of sizes $a_1,\dots,a_s$. A permutation is \emph{strongly
$\alpha$-separated} if each block lies in a single cycle and distinct blocks lie in
distinct cycles; with $K=k$ marked points, this is the event
$\Rr(\pi)=\{B_1,\dots,B_s\}$. Put
\begin{gather*}
  f_\alpha(n):=\PP\bigl[\sigma\tau\ \text{is strongly }\alpha\text{-separated}\bigr],
  \qquad
  P_\alpha:=\prod_{i=1}^{s}(a_i-1)!,\\
  \theta:=n(n+1),\qquad \theta_J:=J(J+1).
\end{gather*}
The probability depends only on the multiset of parts of $\alpha$, and after
relabelling every $G(\Pi)$ is of this form. Two classical
cases are $f_{(2)}(n)=\tfrac12$ for odd $n$ \cite{Sta11,CMS12} and
$f_{(1^k)}(n)=1/k!$ for $n-k$ odd \cite{BDMS14}; in both, the value for one
parity of $n$ is a constant, while for the other it is a genuine rational
function.

F\'eray and Rattan \cite[Prop.~5.8]{FR15} proved that $f_\alpha$ is a rational
function of $n$ on each parity class and exhibited a denominator. In the
notation of the present paper (their composition has size $k$ and length $s$)
that denominator is
\begin{equation}\label{eq:FRden}
  \prod_{J=s-1}^{k-1}(n-J)(n+J+1)\quad(n-s\text{ even}),\qquad
  \prod_{J=s}^{k-1}(n-J)(n+J+1)\quad(n-s\text{ odd}).
\end{equation}
Immediately after their proposition they note that computations of Du and
Stanley indicate that these fractions are not in reduced form, and that the
cancellations were not explained by their induction formula. Chen
\cite[\S6]{Che22} observed the same phenomenon in an explicit formula obtained
by a different method. The first purpose of this paper is to identify the reduced
form and to explain the cancellation.

\subsection{The reduced form}

Since $(n-J)(n+J+1)=\theta-\theta_J$, the denominator \eqref{eq:FRden} is a
product of factors $\theta-\theta_J$ over an interval of $J$.

\begin{theorem}\label{thm:main}
Let $\alpha=(a_1,\dots,a_s)\vDash k$. For $J\ge1$ put
\begin{equation}\label{eq:Gamma2var}
  \Gamma_J(\alpha):=\frac{2(2J+1)\,(J+1)!\,P_\alpha}{(J+k)!}\,
  \bigl[x^{J+1}y^{J-1}\bigr]\Bigl\{(x-y)^{J-1}\prod_{i=1}^{s}
  \bigl((1+y)^{a_i}-(1+x)^{a_i}\bigr)\Bigr\}.
\end{equation}
Then for every integer $n\ge k$,
\begin{equation}\label{eq:main}
  f_\alpha(n)=\frac{P_\alpha}{k!}
  +\sum_{\substack{1\le J\le k-1\\ J\not\equiv n\ (\mathrm{mod}\ 2)}}
  \frac{\Gamma_J(\alpha)}{\theta-\theta_J},\qquad \theta=n(n+1).
\end{equation}
Moreover $\Gamma_J(\alpha)=0$ for $J<s-1$, while $\Gamma_{s-1}(\alpha)>0$ if
$s\ge2$ and $\Gamma_s(\alpha)<0$ if $s\le k-1$.
\end{theorem}

The summands of \eqref{eq:main} have pairwise distinct poles, and the constant
term has none, so \eqref{eq:main} is the partial-fraction decomposition of
$f_\alpha$ on each parity class. Hence the reduced denominator of $f_\alpha$ on
the class of $n$ is
\[
  \prod_{J\in\mathcal J_n(\alpha)}(n-J)(n+J+1),\qquad
  \mathcal J_n(\alpha):=\{J:\ s-1\le J\le k-1,\ J\ge1,\ J\not\equiv n\ (2),\
  \Gamma_J(\alpha)\neq0\}.
\]
Comparing with \eqref{eq:FRden} gives the following answer to the question of
F\'eray and Rattan.

\begin{corollary}\label{cor:whichcancel}
Relative to \eqref{eq:FRden}, the factors $\theta-\theta_J$ that cancel are
exactly those in the following three disjoint families:
\begin{enumerate}
\item[\rm(C1)] every $J\equiv n\pmod2$ --- half of the factors, a different half
on each parity class;
\item[\rm(C2)] $J=0$, which occurs in \eqref{eq:FRden} only for $s=1$ and $n$ odd;
\item[\rm(C3)] the $J\not\equiv n$ with $J\ge1$ and $\Gamma_J(\alpha)=0$.
\end{enumerate}
The families {\rm(C1)} and {\rm(C2)} depend only on $(k,s,n\bmod2)$. The family
{\rm(C3)} never contains the two smallest admissible indices $J=s-1$ and $J=s$,
and it is empty when $s=1$ or $s=k$.
\end{corollary}

For $\alpha=(1^m)$ the index set of \eqref{eq:main} is contained in $\{m-1\}$,
and when $n-m$ is odd it is empty; this is the collapse
$f_{(1^m)}=1/m!$ recorded by Chen \cite[\S6]{Che22} and, for the value, by
Bernardi, Du, Morales and Stanley \cite{BDMS14}. For a single block $\alpha=(k)$,
formula \eqref{eq:main} is equivalent to Mui's coalescence formula \cite{Mui},
which Mui proves combinatorially (Remark~\ref{rem:mui}); our new content is the
case $s\ge2$, which Mui leaves open.

\subsection{The mechanism}

The proof rests on an integral formula of Boccara \cite{Boc80} for the number
$N(\rho)$ of factorisations of $\rho\in\Sym_n$ into two $n$-cycles:
\[
  N(\rho)=(n-1)!\int_0^1\prod_{c}\psi_{\ell_c}(x)\,dx,\qquad
  \psi_m(x)=(1-x)^m-(-x)^m,
\]
the product running over the cycles of $\rho$ with lengths $\ell_c$. The
substitution $x\mapsto1-x$ multiplies the integrand by the sign $\eps(\rho)$.
After summing over separated permutations and extracting the dependence on $n$,
$f_\alpha$ splits as $\cA(\theta)+(-1)^n\cB(\theta)$ with $\cA,\cB$ rational in
$\theta$, and the same reflection, now applied inside a Beta integral, shows that
$\Res_{\theta_J}\cB=(-1)^{J+1}\Res_{\theta_J}\cA$. The two contributions
therefore add at $\theta_J$ when $J\not\equiv n$ and cancel when $J\equiv n$.
In a hyperbolic coordinate the reflection becomes $w\mapsto-w$ and
$\psi_m=(2\sinh w)^{1-m}\sinh(mw)/\sinh w$; see \S\ref{sec:hyp}.

\subsection{The residues}

Let $U_1,\dots,U_s$ be independent, with $U_i$ uniform on
$\{0,1,\dots,a_i-1\}$, and put $X_\alpha:=U_1+\cdots+U_s$. Write
$N:=k-s$, $D:=J+1-s$, and $p_j(\alpha):=\sum_ia_i^{\,j}$.

\begin{theorem}\label{thm:moment}
For $1\le J\le k-1$,
\begin{equation}\label{eq:moment}
  \Gamma_J(\alpha)=(-1)^{J+s-1}\,\frac{2(2J+1)(J+1)!\,\prod_ia_i!}{(J+k)!}
  \sum_{m=0}^{D}(-1)^m\binom{J+s+m-1}{s+m}\binom{N-m}{D-m}\,
  \E\binom{X_\alpha}{m},
\end{equation}
the sum being empty if $D<0$. Consequently $\Gamma_J(\alpha)/\prod_ia_i!$
depends on $\alpha$ only through $k$, $s$ and the even power sums
$p_2,p_4,\dots,p_{2\lfloor D/2\rfloor}$, and
\[
  \Gamma_{s-1}(\alpha)=\frac{2\,(2s-1)!\,\prod_ia_i!}{(s-2)!\,(k+s-1)!},\qquad
  \Gamma_{s}(\alpha)=-\frac{(2s+1)!\,(k-s)\,\prod_ia_i!}{s!\,(k+s)!}.
\]
\end{theorem}

The dependence on even power sums alone reflects the symmetry of $X_\alpha$
about its mean. The next two residues are the first that see the shape of
$\alpha$, and they see it only through $p_2$.

\begin{theorem}\label{thm:linear}
Let $\alpha\vDash k$ have $s$ parts and put
\[
  p_2^{(1)}(k,s):=\frac{3(s-1)k^2+6(2s+1)k-s(s+1)(s+5)}{(s+1)(2s+1)},\qquad
  p_2^{(2)}(k,s):=\frac{3k(k+2)-s(s+3)}{2s+3}.
\]
Then
\begin{align*}
  \Gamma_{s+1}(\alpha)&=\frac{(2s+3)\,(2s+2)!\,\prod_ia_i!}{12\,s!\,(k+s+1)!}
    \bigl(p_2(\alpha)-p_2^{(1)}(k,s)\bigr),\\
  \Gamma_{s+2}(\alpha)&=-\frac{(2s+5)\,(2s+4)!\,(k-s-2)\,\prod_ia_i!}{24\,(s+2)!\,(k+s+2)!}
    \bigl(p_2(\alpha)-p_2^{(2)}(k,s)\bigr),
\end{align*}
whenever the index is at most $k-1$. In particular $\Gamma_{s+1}(\alpha)=0$ if
and only if $p_2(\alpha)=p_2^{(1)}(k,s)$, and $\Gamma_{s+2}(\alpha)=0$ if and
only if $p_2(\alpha)=p_2^{(2)}(k,s)$.
\end{theorem}

Both thresholds are attained. The smallest example is $\alpha=(3,2,1)$, for
which $p_2=14=p_2^{(2)}(6,3)$, so that $\Gamma_5((3,2,1))=0$ and the factor
$\theta-30$ is absent from $f_{(3,2,1)}$ for even $n$. All exceptional pairs
with $k\le16$ and $J\le s+2$ are listed in Table~\ref{tab:census}.

Finally we record identities satisfied by the residues
(Theorems~\ref{thm:sumrules}, \ref{thm:lattice} and \ref{thm:resrec}): for every
$\alpha\vDash k$ with $m_1$ parts equal to $1$,
\[
  \sum_{J=1}^{k-1}\Gamma_J(\alpha)=\frac{2P_\alpha(m_1-1)}{(k-1)!},\qquad
  \sum_{J=1}^{k-1}(-1)^J\Gamma_J(\alpha)=\frac{(-1)^{s+1}2P_\alpha}{(k-2)!},
\]
\[
  \bigl(\theta_{k-1}-\theta_J\bigr)\Gamma_J(\alpha)=\sum_{h:\,a_h\ge2}a_h(a_h-1)\,
  \Gamma_J(\alpha-\delta_h)\qquad(1\le J\le k-2),
\]
where $\alpha-\delta_h$ lowers the $h$-th part by one. Summed over the set
partitions of $[k]$, the residues cancel, and with alternating signs they
collapse onto the one-block residue. The same summation gives the reduced form of
the \emph{weak} separation probability of \cite{BDMS14} with nonnegative residues
in closed form (Corollary~\ref{cor:weak}).

\subsection{Two cycles of fixed length}\label{sec:introk}

We now let $\sigma$ and $\tau$ be uniform on the set $\cC_k\subset\Sym_n$ of
$k$-cycles, that is, of permutations with one cycle of length $k$ and $n-k$ fixed
points, so that $|\cC_k|=\binom nk(k-1)!$. In the rest of this introduction and in
Part~2, $k$ denotes this common length and $K$ the number of marked points;
compositions play no role there, and the case $k=n$ is that of
\S\ref{sec:introfull}. For a partition $\rho\vdash n$ we write $C_\rho\subset\Sym_n$
for the corresponding conjugacy class. Besides the marked-point probabilities
$F(\Pi)$ and $G(\Pi)$ we determine the law of $\type(\pi)$. Throughout, $k$ and $K$
are fixed and $n$ is a free parameter; every statement below is to hold for all
admissible $n$ at once. In this non-maximal regime the behaviour differs from that
of \S\ref{sec:introfull} in a way we make precise, and the whole problem localises
onto a set of size at most $2k$.

Write $\bar\rho$ for the multiset of parts of $\rho$ that exceed $1$, and
$d=|\bar\rho|$, so that $\rho=\bar\rho\cup1^{n-d}$; we call $\bar\rho$ the
\emph{reduced type}. As $n$ grows with the shape of $\rho$ held fixed it is
$\bar\rho$ that is held fixed, and this is the only parametrisation under which
the question of the $n$-dependence of $\PP[\pi\in C_\rho]$ is well posed. Set
\[
  A=\supp\sigma,\quad B=\supp\tau,\quad I=A\cap B,\quad M=|I|,\quad
  U=A\cup B,\quad a=k-M.
\]
The first result reduces everything to a finite family of constants which do not
involve $n$.

\begin{theorem}\label{kc:thm:local}
There are constants $q_{k,m}(\nu)\in\Q$, indexed by $0\le m\le k$ and
$\nu\vdash2k-m$ and independent of $n$, such that for every $n\ge k$ and every
$\rho\vdash n$,
\[
  \PP[\pi\in C_\rho]=\sum_{m=0}^{k}\frac{\binom km\binom{n-k}{k-m}}{\binom nk}\,
  q_{k,m}\bigl(\bar\rho\cup1^{2k-m-d}\bigr),
\]
a term being zero when $2k-m<d$. Here $q_{k,m}(\nu)$ is the probability that $\pi$
restricted to $U$ has cycle type $\nu$, conditionally on $M=m$.
\end{theorem}

The constants $q_{k,m}(\nu)$ are the substance of the matter, and the main result of
Part~2 evaluates them. We write $(x)_j=x(x-1)\cdots(x-j+1)$ for the falling factorial,
$(x)_0=1$, and for a tuple $e=(e_1,\dots,e_r)$ of positive integers we set
$|e|=e_1+\dots+e_r$ and
\begin{equation}\label{kc:eq:DD}
  \cD_D(e):=\sum_{\substack{d_1,\dots,d_r\ge1\\ d_1+\dots+d_r=D}}\ \prod_{i=1}^{r}\binom{e_i}{d_i}
  =[w^D]\prod_{i=1}^{r}\bigl((1+w)^{e_i}-1\bigr).
\end{equation}

\begin{theorem}\label{kc:thm:main}
Let $m\ge1$, let $a=k-m$, and let $\nu\vdash2k-m$ have parts $\nu_1,\dots,\nu_r$
and multiplicities $m_L$. Then, writing $e_i=\nu_i-2j_i$,
\begin{equation}\label{kc:eq:main}
  q_{k,m}(\nu)=\frac{(-1)^mm}{\binom{a+m-1}{m-1}^2\prod_Lm_L!}
  \sum_{\substack{j_1,\dots,j_r\ge0\\ J:=j_1+\dots+j_r\le a}}(-1)^J\binom{2(a-J)}{a-J}
  \Bigl(\prod_{i=1}^{r}\frac{1}{\nu_i-j_i}\binom{\nu_i-j_i}{j_i}\Bigr)\cT_m(e),
\end{equation}
where
\begin{equation}\label{kc:eq:Tm}
  \cT_m(e)=\sum_{D=r}^{m}\frac{(-1)^D}{m+1-D}\binom{|e|-D}{m-D}\cD_D(e),
\end{equation}
and, whenever $|e|>m$, this last quantity is given by the two terms
\begin{equation}\label{kc:eq:Tm2}
  \cT_m(e)=\frac{(-1)^r+(-1)^m}{|e|-m}\,\cD_{m+1}(e).
\end{equation}
\end{theorem}

Every ingredient of \eqref{kc:eq:main} is a binomial coefficient. The factor
$(-1)^r+(-1)^m$ in \eqref{kc:eq:Tm2} is the sign obstruction: it forces
$q_{k,m}(\nu)=0$ unless $m\equiv\ell(\nu)\pmod2$, which is the assertion that $\pi$
is an even permutation. In \S\ref{kc:sec:consequences} we record the specialisations
of \eqref{kc:eq:main} to $\nu$ with one and with two parts, and closed expressions for
the families $\nu=(L,1^{m-1})$ and $\nu=(2^r)$; in Corollary~\ref{kc:cor:complexity}
we note that \eqref{kc:eq:main} may be reorganised so as to evaluate $q_{k,m}(\nu)$ in
$O(k^5)$ arithmetic operations, independently of $n$.

Since the constants of Theorem~\ref{kc:thm:local} do not involve $n$, and the
weights are hypergeometric, uniformity in $n$ is immediate in the following sharp
form.

\begin{theorem}\label{kc:thm:poly}
Fix $k\ge1$ and a reduced type $\bar\rho$ with $d=|\bar\rho|$. Then
\[
  (n)_k\cdot\PP[\pi\in C_\rho]=\sum_{m=0}^{k}\binom km\frac{k!}{(k-m)!}\,
  q_{k,m}\bigl(\bar\rho\cup1^{2k-m-d}\bigr)\,(n-k)_{k-m}
\]
is a polynomial in $n$ of degree at most $k$ with rational coefficients, and the
identity holds for every integer $n\ge\max(k,d)$. In particular
$\PP[\pi\in C_\rho]$ is a rational function of $n$ whose denominator divides
$(n)_k=n(n-1)\cdots(n-k+1)$, given by one formula for all such $n$, with no
dependence on $n\bmod2$, on $n\bmod k$, or on any other modulus.
\end{theorem}

The marked-point law is governed by the same constants. The mechanism is that
$\pi$ is conjugation-invariant in law, so that conditionally on its cycle type it
is uniform on the corresponding class; the marked-point probabilities then follow
from Theorem~\ref{kc:thm:local} together with an elementary computation for uniform
random set partitions, carried out in Lemma~\ref{kc:lem:unif}.

\begin{theorem}\label{kc:thm:marked}
Let $k,K\ge1$, let $\Pi$ be a set partition of $\{1,\dots,K\}$, and let
$n\ge\max(k,K)$. Then
\[
  F(\Pi)=\sum_{\bar\rho:\,|\bar\rho|\le2k}\PP\bigl[\pi\text{ has reduced type }\bar\rho\bigr]\cdot
  F^{\mathrm{unif}}_{\bar\rho}(\Pi),
\]
a finite sum whose index set does not depend on $n$, with $F^{\mathrm{unif}}_{\bar\rho}(\Pi)$
given by \eqref{kc:eq:Funif}. Consequently $(n)_k(n)_KF(\Pi)$ is a polynomial in $n$
of degree at most $k+K$, given by one formula for all such $n$ and with no
dependence on any residue class of $n$; the same holds for $G(\Pi)$, by M\"obius
inversion over the partition lattice.
\end{theorem}

For two marked points the localisation yields a formula which is closed in $k$
and $n$ jointly. Write $g_k(n)$ for the probability that $1$ and $2$ lie in the
same cycle of $\pi$, and let
\begin{equation}\label{kc:eq:P2}
  P_2(m)=\begin{cases}\dfrac12,& m\text{ odd},\\[8pt]
  \dfrac{(m-2)(m+3)}{2(m-1)(m+2)},& m\text{ even},\end{cases}
\end{equation}
For $m\ge2$ this is $f_{(2)}(m)$, the probability that two given points lie in
the same cycle of a product of two full $m$-cycles: it is Theorem~\ref{thm:main}
with $\Gamma_1((2))=-2$ (Proposition~\ref{prop:coal}), and is due to Stanley
\cite{Sta11}.

\begin{theorem}\label{kc:thm:twopoint}
For all $n\ge k\ge2$,
\[
  g_k(n)=\frac{1}{n(n-1)}\sum_{m=0}^{k}\frac{\binom km\binom{n-k}{k-m}}{\binom nk}\,\Xi(k,m),
\]
where $\Xi(k,0)=2k(k-1)$ and, for $m\ge1$, with $a=k-m$ and $P=P_2(m)$,
\[
  \Xi(k,m)=m(m-1)P+\frac{2a(a-1)}{m+1}\bigl(2+(m-1)P\bigr)
  +\frac{2a(m+k)}{m}\bigl(1+(m-1)P\bigr).
\]
\end{theorem}

Theorems~\ref{kc:thm:poly} and~\ref{kc:thm:marked} say that for fixed $k$ no residue
class of $n$ is distinguished. For $k=n$ this fails: the parity of $n$ enters
through \eqref{kc:eq:P2}, and in general through Theorem~\ref{thm:main}. The last
result of Part~2 locates the transition. All the
residue-class dependence is carried by the single kernel $\kappa(s):=\E[(-s)^M]$,
and specifically by its value at $s=1$.

\begin{theorem}\label{kc:thm:kernel}
For all $1\le k\le n$, with $c=n-k$,
\[
  \kappa(1)=\E\bigl[(-1)^M\bigr]=\sum_{r=0}^{k}\frac{(-2)^r\,(k)_r^{\,2}}{r!\,(n)_r}
  =(-1)^n\sum_{r=0}^{c}\frac{(-2)^r\,(c)_r^{\,2}}{r!\,(n)_r}
  =\frac{[t^k](1-t)^k(1+t)^{n-k}}{\binom nk}.
\]
If $c^2/n\to\lambda\in[0,\infty)$ as $n\to\infty$, then
$\kappa(1)=(-1)^n\bigl(e^{-2\lambda}+o(1)\bigr)$. At $n=2k$ one has $\kappa(1)=0$
for $k$ odd and $\kappa(1)=(-1)^{k/2}\binom{k}{k/2}\big/\binom{2k}{k}$ for $k$ even,
so that $|\kappa(1)|\sim\sqrt2\,2^{-k}$.
\end{theorem}

Thus the transition sits at $n-k\asymp\sqrt n$: the oscillation is of full
strength when $n-k=o(\sqrt n)$ and is $o(1)$ when $(n-k)/\sqrt n\to\infty$, with
the Gaussian profile $e^{-2\lambda}$ in the critical window.

\begin{remark}\label{kc:rem:profile}
The profile $e^{-2\lambda}$ of Theorem~\ref{kc:thm:kernel} is a statement about the
critical window and not a global rate. At $c=n/2$ it would predict
$e^{-n/2}=e^{-k}$, whereas the exact value is
$\sqrt2\,2^{-k}=\sqrt2\,e^{-k\log2}$. The decay of $|\kappa(1)|$ for
$\sqrt n\ll c\le n/2$ is governed by the asymptotics of the Krawtchouk polynomial
$K_k(k;n)=[t^k](1-t)^k(1+t)^{n-k}$, which we do not pursue here.
\end{remark}

\begin{remark}\label{kc:rem:k1k2}
The arguments below never use that the two cycle lengths are equal, and carry
over with only notational changes to the product of a uniform $k_1$-cycle and an
independent uniform $k_2$-cycle, the denominators in Theorem~\ref{kc:thm:poly}
becoming $(n)_{k_1}$ and $(n)_{k_2}$. The case of $r>2$ factors is treated in
\S\ref{kc:sec:several}, where the localisation takes a different form.
\end{remark}

\subsection{Background}\label{kc:sec:prior}

The enumeration of factorisations of a permutation into two cycles of prescribed
lengths is classical. Bertram \cite{Ber72} characterised those permutations which
are a product of two cycles of given lengths, and Bertram and Wei \cite{BW80} gave
the corresponding enumeration for two large cycles. Boccara \cite{Boc80}
obtained the integral formula of Lemma~\ref{lem:int} for the number
$\gamma_n(n,n,C)$ of representations of a permutation of class $C$ as a product of
two $n$-cycles; his Theorem~5.1 treats an $n$-cycle times an $m$-cycle,
and his Theorem~7.2 evaluates $\gamma_n(l,m,C)$ for all $l$ and $m$. The reduction
from general $(l,m)$ to the case of two full cycles is the support-contraction
theorem of his earlier paper \cite{Boc78}: for supports $A'$ and $A''$ meeting in a
nonempty set, the factorisations of $P$ into cycles with those supports are in
bijection with the factorisations, into two full cycles on $A'\cap A''$, of the
permutation obtained from $P$ by contracting away $A\setminus(A'\cap A'')$.
Specialised to $l=m=k$, Boccara's Theorem~7.2 gives the count underlying
Theorem~\ref{kc:thm:local}. What it does not give is the uniformity in $n$ asserted
in Theorem~\ref{kc:thm:poly}: the range of summation there is
$D\le\lambda\le F$ with $D=\max(0,\lceil(n+k-l-m)/2\rceil)$ and
$F=\min(f,n-1,n-m)$, and so moves with $n$. Lemma~\ref{kc:lem:gluing} below is a
bijective form of the contraction theorem of \cite{Boc78}, refined to keep track of
cycle lengths, which is what the rest of the argument requires.

For two full cycles the cycle structure of $\pi$ has been studied from many points
of view: its number of cycles by Zagier \cite{Zag95} and Stanley \cite{Sta81}, the
question of whether two given points share a cycle by Stanley \cite{Sta11},
answering a question of B\'ona, with a bijective proof by Cori, Marcus and
Schaeffer \cite{CMS12}, and the general separation problem by Bernardi, Du, Morales
and Stanley \cite{BDMS14}, F\'eray and Rattan \cite{FR15}, who also generalise
Boccara's theorem, Chen \cite{Che22} and Mui \cite{Mui}. Chen's framework \cite{Che22,Che23} also recovers the results of
Boccara, Zagier, Stanley and F\'eray--Vassilieva in a unified way; bijective and
genus-theoretic methods for products of full cycles were developed by Goupil and
Schaeffer \cite{GS98}, by Morales and Vassilieva \cite{MV09}, by F\'eray and
Vassilieva \cite{FV12} and by Bernardi and Morales \cite{BM13}; and B\'ona and
Pittel \cite{BP} studied the cycle structure of a product of two random $n$-cycles
asymptotically.

For fixed $k$ the qualitative part of Theorem~\ref{kc:thm:poly} --- that
$\PP[\pi\in C_\rho]$ is a rational function of $n$ with no dependence on a residue
class --- may be deduced from the theorem of Farahat and Higman \cite{FH59} that
the structure constants of the centre of $\Z[\Sym_n]$, written in reduced
cycle-type coordinates, are polynomial in $n$; see also the partial-permutation
formalism of Ivanov and Kerov \cite{IK}, which is the natural setting for
statements of this kind. What Theorem~\ref{kc:thm:poly} adds is the sharp
denominator $(n)_k$ and the degree bound $k$, together with an explicit formula,
and a mechanism which also yields Theorems~\ref{kc:thm:marked}--\ref{kc:thm:kernel} and
the extension of \S\ref{kc:sec:several}.

\subsection{Organisation}
Part~1 treats two full cycles. Section~\ref{sec:hook} recalls the hook-character
computation behind Boccara's integral, Section~\ref{sec:AB} splits $f_\alpha$ into
two pole families, and Section~\ref{sec:parity} proves the reflection identity and
the reduced form. Section~\ref{sec:classical} compares with
\cite{FR15,Che22,Mui,BDMS14}. Section~\ref{sec:respoly} evaluates the residues in
closed form and proves Theorems~\ref{thm:main} and~\ref{thm:moment};
Section~\ref{sec:structure} proves Theorem~\ref{thm:linear}, and
Section~\ref{sec:identities} the identities. Section~\ref{sec:hyp} gives the
hyperbolic and $\mathfrak{sl}_2$ reading of the reflection, and
Section~\ref{sec:open} lists open problems.

Part~2 treats two cycles of a fixed length $k$. Section~\ref{kc:sec:outline}
outlines the argument and fixes notation, Section~\ref{kc:sec:local} proves the
localisation, and Section~\ref{kc:sec:constants} evaluates the local constants.
Sections~\ref{kc:sec:type}--\ref{kc:sec:twopoint} treat the cycle type and the
marked points, Section~\ref{kc:sec:threshold} locates the parity threshold, and
Section~\ref{kc:sec:several} discusses products of more than two cycles.

\part{Two full cycles}

\section{Boccara's integral}\label{sec:hook}

For $\rho\in\Sym_n$ let $\ell_c$ be the lengths of its cycles, $r(\rho)$ their
number and $\eps(\rho)=(-1)^{n-r(\rho)}$ its sign, and put
\[
  N(\rho):=\#\{(\sigma,\tau)\in\Cyc_n\times\Cyc_n:\ \sigma\tau=\rho\}.
\]
Throughout we use the two variables
\[
  p:=1-x,\qquad q:=-x,\qquad\text{so that}\qquad p-q=1,
\]
and the polynomials $\psi_m(x):=p^m-q^m=(1-x)^m-(-x)^m$, with $\psi_1=1$.

\begin{lemma}\label{lem:hookdet}
For $\rho\in\Sym_n$,
\[
  \sum_{j=0}^{n-1}\chi^{(n-j,1^j)}(\rho)\,t^{j}=\frac{1}{1+t}\prod_c\bigl(1-(-t)^{\ell_c}\bigr).
\]
\end{lemma}

\begin{proof}
The hook character $\chi^{(n-j,1^j)}$ is the character of $\Lambda^j V$, where $V$
is the $(n-1)$-dimensional standard representation \cite[Prop.~3.12 and
Ex.~4.6]{FH91}.
Hence the left side is $\det(I+tP_\rho|_V)$, where $P_\rho$ is the permutation
matrix. Since $\mathbb C^n=V\oplus\mathbf 1$, this equals
$\det(I+tP_\rho)/(1+t)$, and an $\ell$-cycle contributes
$\prod_{\zeta^\ell=1}(1+\zeta t)=1-(-t)^{\ell}$ to $\det(I+tP_\rho)$.
\end{proof}

\begin{lemma}[Boccara \cite{Boc80}]\label{lem:int}
For $\rho\in\Sym_n$,
\[
  N(\rho)=(n-1)!\int_0^1\prod_c\psi_{\ell_c}(x)\,dx .
\]
\end{lemma}

\begin{proof}
By the Frobenius formula,
$N(\rho)=\frac{|\Cyc_n|^2}{n!}\sum_\lambda\chi^\lambda(\rho)\chi^\lambda(\Cyc_n)^2/\chi^\lambda(1)$.
By the Murnaghan--Nakayama rule $\chi^\lambda(\Cyc_n)=0$ unless $\lambda$ is a
hook $(n-j,1^j)$, where it equals $(-1)^j$, and $\chi^{(n-j,1^j)}(1)=\binom{n-1}{j}$.
Using $\binom{n-1}{j}^{-1}=n\int_0^1x^j(1-x)^{n-1-j}dx$ we get
\[
  N(\rho)=(n-1)!\int_0^1(1-x)^{n-1}\sum_j\chi^{(n-j,1^j)}(\rho)\,t^j\,dx,
  \qquad t=\frac{x}{1-x}.
\]
By Lemma~\ref{lem:hookdet}, and since $1+t=(1-x)^{-1}$ and
$1-(-t)^m=\psi_m(x)/(1-x)^m$, the integrand is $\prod_c\psi_{\ell_c}(x)$.
\end{proof}

Boccara obtained this formula in \cite{Boc80}; Cori, Marcus and Schaeffer
\cite{CMS12} give an integral-free version with a bijective proof. The following
observation drives everything below.

\begin{lemma}\label{lem:reflect}
$\psi_m(1-x)=(-1)^{m+1}\psi_m(x)$ for every $m\ge1$. Consequently
$\prod_c\psi_{\ell_c}(1-x)=\eps(\rho)\prod_c\psi_{\ell_c}(x)$, and $N(\rho)=0$ when
$\rho$ is odd.
\end{lemma}

\begin{proof}
Under $x\mapsto1-x$ we have $(p,q)\mapsto(-q,-p)$, so
$\psi_m\mapsto(-q)^m-(-p)^m=(-1)^{m+1}\psi_m$. Taking the product over the cycles
gives the sign $(-1)^{\sum_c(\ell_c+1)}=(-1)^{n+r(\rho)}=\eps(\rho)$.
\end{proof}

\section{The two pole families}\label{sec:AB}

\begin{lemma}\label{lem:expform}
Put $A:=p/(1-pz)$ and $B:=q/(1-qz)$, as formal power series in $z$ over
$\Q[x]$. Then
\[
  f_\alpha(n)=\frac{(n-k)!\,P_\alpha}{(n-1)!}\int_0^1[z^{n-k}]\,F_\alpha(z,x)\,dx,
  \qquad
  F_\alpha:=\frac{1-qz}{1-pz}\prod_{i=1}^{s}\bigl(A^{a_i}-B^{a_i}\bigr).
\]
\end{lemma}

\begin{proof}
By Lemma~\ref{lem:int},
$f_\alpha(n)=\frac{1}{(n-1)!}\int_0^1W_\alpha\,dx$ with
$W_\alpha=\sum_\rho\prod_c\psi_{\ell_c}$, the sum over strongly
$\alpha$-separated $\rho\in\Sym_n$. Such a $\rho$ is obtained by choosing disjoint
sets $U_1,\dots,U_s$ of letters from $[n]\setminus[k]$, a single cycle on each
$B_i\sqcup U_i$, and an arbitrary permutation of the remaining letters. We use
exponential generating functions in the $n-k$ letters outside $[k]$. A cycle
through a block of size $a$ and $u$ further letters can be formed in $(a+u-1)!$
ways, and
\[
  \sum_{u\ge0}(a+u-1)!\,w^{a+u}\frac{z^u}{u!}=(a-1)!\,\frac{w^a}{(1-wz)^a};
\]
applying this with $w=p$ and $w=q$ and subtracting, block $i$ contributes
$(a_i-1)!\,(A^{a_i}-B^{a_i})$. By the exponential formula the remaining
permutation contributes
$\exp\bigl(\sum_{\ell\ge1}\psi_\ell z^\ell/\ell\bigr)=(1-qz)/(1-pz)$.
\end{proof}

\begin{lemma}\label{lem:group}
Define $c_j=c_j(\alpha)$ by $\sum_jc_jy^j=\prod_{i=1}^{s}(y^{a_i}-1)$. Then
\[
  F_\alpha=\frac{q}{p}\sum_{j=0}^{k}c_j\,A^{j+1}B^{k-j-1},
\]
and $c_j=(-1)^{s+j}\phi_j$, where
$\Phi_\alpha(y)=\sum_j\phi_jy^j:=\prod_{i=1}^s\bigl(1-(-y)^{a_i}\bigr)$.
\end{lemma}

\begin{proof}
Expand the product over subsets $S\subseteq[s]$ and collect by
$j=\sum_{i\in S}a_i$; note $(1-qz)/(1-pz)=(q/p)(A/B)$.
\end{proof}

\begin{lemma}\label{lem:pf}
Let $m\ge1$ and $m'$ be integers, and use generalised binomial coefficients.
Then
\[
  \frac{1}{(1-pz)^m(1-qz)^{m'}}
  =\sum_{i\ge1}\frac{p^{m'}\binom{m+m'-i-1}{m-i}(-q)^{m-i}}{(1-pz)^i}
  +\sum_{i\ge1}\frac{(-1)^mq^m\binom{m+m'-i-1}{m'-i}p^{m'-i}}{(1-qz)^i},
\]
where the first sum runs over $1\le i\le m$ and the second over $1\le i\le m'$.
If $m'\le0$ and $m>-m'$, the second sum is empty and the identity still holds.
\end{lemma}

\begin{proof}
With $w=1-pz$ and $p-q=1$ one has $1-qz=(1+qw)/p$, so the left side is
$p^{m'}w^{-m}(1+qw)^{-m'}$; its principal part at $w=0$ gives the first sum.
Symmetrically $w'=1-qz$ gives $1-pz=(pw'-1)/q$ and the second sum. For
$m,m'\ge1$ the left side is proper in $z$, so it is the sum of its principal
parts. For $m'\le0$ and $m>-m'$ it is proper with the single pole $z=1/p$, and
$p^{m'}w^{-m}(1+qw)^{-m'}$ has no nonnegative powers of $w$.
\end{proof}

\begin{lemma}\label{lem:thetaprod}
For $J\ge0$ and $n>J$, $\prod_{j=0}^{J}(\theta-\theta_j)=(n+J+1)!/(n-J-1)!$.
\end{lemma}

\begin{proof}
$\theta-\theta_j=(n-j)(n+j+1)$.
\end{proof}

\begin{theorem}\label{thm:AB}
For $\alpha\vDash k$ and $n\ge k$ one has
$f_\alpha(n)=\cA(\theta)+(-1)^n\cB(\theta)$, where
\begin{align}
  \cA(\theta)&=P_\alpha\sum_{j}(-1)^{j+k}c_j\sum_{i=1}^{j+1}\binom{k-i-1}{j+1-i}
     \frac{(k-i+1)!}{(i-1)!}\prod_{j'=0}^{k-i}\frac{1}{\theta-\theta_{j'}},\label{eq:A}\\
  \cB(\theta)&=P_\alpha\sum_{j}(-1)^{j}c_j\sum_{i=1}^{k-j-1}\binom{k-i-1}{k-j-1-i}
     \frac{(k-i-1)!}{(i-1)!}\prod_{j'=1}^{k-i}\frac{1}{\theta-\theta_{j'}}.\label{eq:B}
\end{align}
Both are rational functions of $\theta$ with at most simple poles, all at
$\theta_0,\dots,\theta_{k-1}$; $\cB$ is regular at $\theta_0=0$ and vanishes at
$\theta=\infty$; and $\cA(\infty)=P_\alpha/k!$.
\end{theorem}

\begin{proof}
Put $m=j+1$ and $m'=k-j-1$ in Lemma~\ref{lem:group} and expand
$A^mB^{m'}=p^mq^{m'}(1-pz)^{-m}(1-qz)^{-m'}$ by Lemma~\ref{lem:pf}. Using
$[z^{N}](1-wz)^{-i}=\binom{N+i-1}{N}w^N$ with $N=n-k$,
\[
  \tfrac{q}{p}[z^{N}]A^mB^{m'}
  =\sum_i(-1)^{m-i}\tbinom{k-i-1}{m-i}\tbinom{N+i-1}{N}p^{n-1}q^{k-i+1}
  +\sum_i(-1)^{m}\tbinom{k-i-1}{m'-i}\tbinom{N+i-1}{N}p^{k-i-1}q^{n+1}.
\]
For $a+b=n$ we have $\int_0^1p^aq^b\,dx=(-1)^b\,a!\,b!/(n+1)!$. In the first
family this gives the sign $(-1)^{m-i+k-i+1}=(-1)^{j+k}$ and, with the prefactor
of Lemma~\ref{lem:expform} and Lemma~\ref{lem:thetaprod} (with $J=k-i$), the
factor
\[
  N!\binom{N+i-1}{N}\frac{(k-i+1)!}{(n+k-i+1)!}
  =\frac{(k-i+1)!}{(i-1)!}\prod_{j'=0}^{k-i}\frac{1}{\theta-\theta_{j'}};
\]
this is \eqref{eq:A}. In the second family the sign is $(-1)^{n+j}$ and an extra
factor $(n+1)!/(n-1)!=\theta$ appears, which cancels the factor $j'=0$ because
$\theta_0=0$; this is \eqref{eq:B}. In \eqref{eq:B} one has $k-i\ge1$, so no
summand is constant. In \eqref{eq:A} the only constant summand has $i=k+1$,
hence $j=k$, where $c_k=1$ and the coefficient is $P_\alpha/k!$.
\end{proof}

\section{The reflection identity and the parity law}\label{sec:parity}

\begin{lemma}\label{lem:respr}
For $0\le J\le T$,
\[
  \prod_{\substack{0\le j\le T\\ j\ne J}}\frac{1}{\theta_J-\theta_j}
  =\frac{(-1)^{T-J}(2J+1)}{(T-J)!\,(J+T+1)!},
\]
and for $1\le J\le T$ the same product over $1\le j\le T$, $j\neq J$, equals
$J(J+1)$ times this.
\end{lemma}

\begin{proof}
$\theta_J-\theta_j=(J-j)(J+j+1)$; the two products are $J!(-1)^{T-J}(T-J)!$ and
$(J+T+1)!/\bigl((2J+1)J!\bigr)$.
\end{proof}

For $T\ge1$ and a polynomial $\Psi$ put
$N_T^{(r)}(\Psi):=[y^r]\{(1+y)^{T-1}\Psi(y)\}$, and for $1\le J\le k-1$ define
the linear functionals
\begin{align*}
  L_A(\Psi)&:=\sum_{T=J}^{k-1}\frac{(-1)^{T-J}(T+1)!\,N_T^{(T+1)}(\Psi)}
       {(k-1-T)!\,(T-J)!\,(J+T+1)!},\\
  L_B(\Psi)&:=\sum_{T=J}^{k-1}\frac{(-1)^{T-J}(T-1)!\,N_T^{(T-1)}(\Psi)}
       {(k-1-T)!\,(T-J)!\,(J+T+1)!}.
\end{align*}

\begin{lemma}\label{lem:anti}
$y^k\Phi_\alpha(1/y)=(-1)^{s+k}\Phi_\alpha(y)$. Consequently
$N_T^{(r)}(\Phi_\alpha)=(-1)^{s+k}N_T^{(k+T-1-r)}(\Phi_\alpha)$.
\end{lemma}

\begin{proof}
$y^a\bigl(1-(-1/y)^a\bigr)=-(-1)^a\bigl(1-(-y)^a\bigr)$; multiply over the parts.
The second claim follows because $(1+y)^{T-1}\Phi_\alpha(y)$ has degree
$k+T-1$ and the same antipalindromy.
\end{proof}

\begin{proposition}\label{prop:res}
For $1\le J\le k-1$,
\[
  \Res_{\theta_J}\cA=P_\alpha(2J+1)\,L_A(\Phi_\alpha),\qquad
  \Res_{\theta_J}\cB=(-1)^sP_\alpha(2J+1)J(J+1)\,L_B(\Phi_\alpha).
\]
Moreover $\Res_{\theta_0}\cA=0$.
\end{proposition}

\begin{proof}
In \eqref{eq:A} the summand $(j,i)$ has a pole at $\theta_J$ iff $J\le k-i$. Put
$T=k-i$; then $\frac{(k-i+1)!}{(i-1)!}=\frac{(T+1)!}{(k-1-T)!}$ and
$\binom{k-i-1}{j+1-i}=\binom{T-1}{j+1-k+T}$, and Lemma~\ref{lem:respr} gives
\[
  \Res_{\theta_J}\cA=P_\alpha(-1)^k(2J+1)\sum_{T=J}^{k-1}
  \frac{(-1)^{T-J}(T+1)!}{(k-1-T)!(T-J)!(J+T+1)!}X_T,
\]
where $X_T=\sum_j(-1)^jc_j\binom{T-1}{j+1-k+T}$. Since
$\sum_j(-1)^jc_jy^j=(-1)^s\Phi_\alpha(y)$, Lemma~\ref{lem:anti} gives
\[
  X_T=(-1)^sN_T^{(k-2)}(\Phi_\alpha)=(-1)^kN_T^{(T+1)}(\Phi_\alpha).
\] The computation for $\cB$ is the same, with
$\binom{k-i-1}{k-j-1-i}=\binom{T-1}{j}$ and $Y_T=(-1)^sN_T^{(T-1)}(\Phi_\alpha)$.

For $\theta_0$, every summand of \eqref{eq:A} with $i\le k$ has a simple pole
there, and Lemma~\ref{lem:respr} with $J=0$ gives
\[
  \Res_{\theta_0}\cA=\frac{P_\alpha(-1)^k}{(k-1)!}\sum_{T=0}^{k-1}(-1)^T
  \binom{k-1}{T}[y^{k-2}]\bigl\{\widehat C(y)(1+y)^{T-1}\bigr\},
  \qquad\widehat C(y)=\sum_j(-1)^jc_jy^j,
\]
with $(1+y)^{-1}$ expanded as a power series. As
$\sum_T(-1)^T\binom{k-1}{T}(1+y)^{T-1}=(-y)^{k-1}/(1+y)$, the extracted series has
valuation at least $k-1$, and the coefficient of $y^{k-2}$ vanishes.
\end{proof}

The heart of the matter is the following identity between the two functionals.

\begin{lemma}\label{lem:mono}
For $k\ge2$, $1\le J\le k-1$ and every integer $e$,
\[
  (-1)^kJ(J+1)\,L_B(y^e)=(-1)^{J+1}L_A(y^{k-e}).
\]
\end{lemma}

\begin{proof}
Multiply by $y^e$ and sum over $e$. Since
$\sum_ey^e\binom{T-1}{T-1-e}=(1+y)^{T-1}$ and
$\sum_ey^e\binom{T-1}{T+1-k+e}=y^{k-T-1}(1+y)^{T-1}$, the claim is equivalent to
a polynomial identity in $y$. Put $v=1+y$, $T=J+t$ and $K=k-1-J$, and divide by
$(1+y)^{J-1}$. The identity becomes
\[
  (-1)^KJ(J+1)\sum_{t=0}^K\binom Kt\frac{(-1)^t(J+t-1)!}{(2J+t+1)!}v^t
  =\sum_{t=0}^K\binom Kt\frac{(-1)^t(J+t+1)!}{(2J+t+1)!}(v-1)^{K-t}v^t.
\]
By the Beta integral,
\begin{align*}
  \frac{(J+t-1)!}{(2J+t+1)!}&=\frac{1}{(J+1)!}\int_0^1u^{J+t-1}(1-u)^{J+1}du,\\
  \frac{(J+t+1)!}{(2J+t+1)!}&=\frac{1}{(J-1)!}\int_0^1u^{J+t+1}(1-u)^{J-1}du.
\end{align*}
Since $J(J+1)/(J+1)!=1/(J-1)!$, summing the binomial series reduces the identity
to
\[
  \int_0^1u^{J-1}(1-u)^{J+1}(uv-1)^K\,du=\int_0^1u^{J+1}(1-u)^{J-1}\bigl(v(1-u)-1\bigr)^K\,du,
\]
and the substitution $u\mapsto1-u$ turns one integrand into the other.
\end{proof}

\begin{proposition}\label{prop:resid}
For every $\alpha\vDash k$ and $1\le J\le k-1$,
$\Res_{\theta_J}\cB=(-1)^{J+1}\Res_{\theta_J}\cA$.
\end{proposition}

\begin{proof}
Write $\eps_0=(-1)^{s+k}$, so that $\phi_{k-e}=\eps_0\phi_e$ by
Lemma~\ref{lem:anti}. By linearity and Lemma~\ref{lem:mono},
\[
  (-1)^kJ(J+1)L_B(\Phi_\alpha)=(-1)^{J+1}\sum_e\phi_eL_A(y^{k-e})
  =(-1)^{J+1}\eps_0L_A(\Phi_\alpha),
\]
that is, $(-1)^sJ(J+1)L_B(\Phi_\alpha)=(-1)^{J+1}L_A(\Phi_\alpha)$. Multiply by
$P_\alpha(2J+1)$ and use Proposition~\ref{prop:res}.
\end{proof}

\begin{theorem}\label{thm:parity}
Put $\Gamma_J(\alpha):=2\Res_{\theta_J}\cA=2P_\alpha(2J+1)L_A(\Phi_\alpha)$ for
$1\le J\le k-1$. Then \eqref{eq:main} holds for every $n\ge k$.
\end{theorem}

\begin{proof}
By Theorem~\ref{thm:AB}, $\cA-P_\alpha/k!$ and $\cB$ vanish at infinity and have
simple poles among the $\theta_J$, so
\[
  f_\alpha(n)=\frac{P_\alpha}{k!}+\sum_{J=0}^{k-1}\frac{R_J}{\theta-\theta_J},
  \qquad R_J=\Res_{\theta_J}\cA+(-1)^n\Res_{\theta_J}\cB .
\]
By Proposition~\ref{prop:res} and Theorem~\ref{thm:AB}, $R_0=0$. For
$J\ge1$, Proposition~\ref{prop:resid} gives
$R_J=\Res_{\theta_J}\cA\,\bigl(1-(-1)^{n+J}\bigr)$, which is $0$ for
$J\equiv n$ and $\Gamma_J(\alpha)$ for $J\not\equiv n$.
\end{proof}

In Section~\ref{sec:respoly} we show that this $\Gamma_J$ agrees with
\eqref{eq:Gamma2var}, which completes the proof of the first part of
Theorem~\ref{thm:main}. The underlying involution is $x\mapsto1-x$: it
implements the sign character (Lemma~\ref{lem:reflect}) and it is the
substitution $u\mapsto1-u$ in Lemma~\ref{lem:mono}. The parity law is thus a
reflection of the fact that a product of two $n$-cycles is even.

\section{Comparison with earlier results}\label{sec:classical}

\subsection{Which factors cancel}

\begin{proof}[Proof of Corollary~\ref{cor:whichcancel}]
In the notation of \eqref{eq:FRden}, the F\'eray--Rattan index set is
$\mathcal F=[s-1,k-1]$ if $n\equiv s$ and $\mathcal F=[s,k-1]$ otherwise; the
reduced index set is $\mathcal R=\mathcal J_n(\alpha)$. We first check
$\mathcal R\subseteq\mathcal F$: if $n\not\equiv s$ then $s-1\equiv n$, so $J=s-1$
is excluded from $\mathcal R$ by parity. Now let $J\in\mathcal F\setminus\mathcal R$.
If $J\equiv n$ we are in (C1). Otherwise either $J=0$, which forces $s=1$ and
$n\equiv s$, i.e.\ $n$ odd (C2), or $J\ge1$ and $\Gamma_J(\alpha)=0$ (C3). The
statement about $J=s-1,s$ is the sign part of Theorem~\ref{thm:main}. For $s=1$
the residues are those of Remark~\ref{rem:mui}, all nonzero, and for $s=k$ the
only admissible index is $s-1$.
\end{proof}

\begin{example}
For $\alpha=(2,2,2)$ and $n$ even the surviving factors are
$(\theta-\theta_3)(\theta-\theta_5)=(n-3)(n+4)(n-5)(n+6)$, and for $\alpha=(4,2)$
and $n$ odd they are $(\theta-\theta_2)(\theta-\theta_4)$. In both cases
\eqref{eq:FRden} has four further linear factors. Table~\ref{tab:small} lists the
reduced forms for $k\le4$; on each row the two parity classes have complementary
sets of factors.
\end{example}

\begin{table}[ht]
\centering\small
\renewcommand{\arraystretch}{1.5}
\begin{tabular}{lll}
\toprule
$\alpha$ & $n$ even & $n$ odd\\
\midrule
$(2)$ & $\dfrac{(n-2)(n+3)}{2(n-1)(n+2)}$ & $\dfrac12$\\
$(1,1)$ & $\dfrac{\theta+2}{2(n-1)(n+2)}$ & $\dfrac12$\\
$(3)$ & $\dfrac{\theta-11}{3(n-1)(n+2)}$ & $\dfrac{\theta-3}{3(n-2)(n+3)}$\\
$(2,1)$ & $\dfrac{\theta+4}{6(n-1)(n+2)}$ & $\dfrac{(n-3)(n+4)}{6(n-2)(n+3)}$\\
$(1,1,1)$ & $\dfrac16$ & $\dfrac{\theta+6}{6(n-2)(n+3)}$\\
$(4)$ & $\dfrac{(n-4)(n+5)(\theta-10)}{4(n-3)(n-1)(n+2)(n+4)}$ & $\dfrac{\theta+2}{4(n-2)(n+3)}$\\
$(3,1)$ & $\dfrac{\theta^2-2\theta-72}{12(n-3)(n-1)(n+2)(n+4)}$ & $\dfrac{\theta-18}{12(n-2)(n+3)}$\\
$(2,2)$ & $\dfrac{\theta^2-6\theta-88}{24(n-3)(n-1)(n+2)(n+4)}$ & $\dfrac{\theta-22}{24(n-2)(n+3)}$\\
$(2,1,1)$ & $\dfrac{(n-4)(n+5)}{24(n-3)(n+4)}$ & $\dfrac{\theta+10}{24(n-2)(n+3)}$\\
$(1,1,1,1)$ & $\dfrac{\theta+12}{24(n-3)(n+4)}$ & $\dfrac1{24}$\\
\bottomrule
\end{tabular}
\caption{Reduced forms of $f_\alpha(n)$ for $k\le4$, with $\theta=n(n+1)$.}
\label{tab:small}
\end{table}

\subsection{Single blocks and singletons}

\begin{proposition}\label{prop:coal}
For $\alpha=(k)$ and $1\le J\le k-1$,
\[
  \Gamma_J\bigl((k)\bigr)=\frac{2(-1)^J(2J+1)\,k!\,(k-1)!}{(k-1-J)!\,(k+J)!}.
\]
For $\alpha=(1^k)$, $\Gamma_J=0$ for $J<k-1$ and $\Gamma_{k-1}=2/(k-2)!$, so that
$f_{(1^k)}(n)=\frac1{k!}$ if $n-k$ is odd and
$f_{(1^k)}(n)=\frac1{k!}\bigl(1+\frac{2k(k-1)}{(n-k+1)(n+k)}\bigr)$ if $n-k$ is even.
\end{proposition}

\begin{proof}
For $\alpha=(k)$, $\Phi_\alpha=1-(-y)^k$ and $N_T^{(T+1)}(\Phi_\alpha)=-(-1)^k\binom{T-1}{k-2}$,
which vanishes unless $T=k-1$; only that term survives in $L_A$. For
$\alpha=(1^k)$, $s=k$ and the formula is Theorem~\ref{thm:moment} with $s=k$.
\end{proof}

The formula for $(1^k)$ is due to Bernardi, Du, Morales and Stanley
\cite{BDMS14}.

\begin{remark}\label{rem:mui}
Mui \cite{Mui} proves combinatorially that
\[
  f_{(k)}(n)=\frac1k+\frac{4(-1)^n}{\binom{2k}{k}}
   \sum_{\substack{1\le i\le k-1\\ i\not\equiv n\,(2)}}\binom{2k-1}{k+i}
   \Bigl(\frac1{n+i+1}-\frac1{n-i}\Bigr).
\]
Since $\frac1{n+i+1}-\frac1{n-i}=-\frac{2i+1}{\theta-\theta_i}$, since
$i\not\equiv n$ forces $(-1)^n=-(-1)^i$, and since
$\binom{2k-1}{k+i}/\binom{2k}{k}=\frac{k!\,(k-1)!}{2\,(k+i)!\,(k-1-i)!}$, this is
\eqref{eq:main} with the residues of Proposition~\ref{prop:coal}. For $s=1$ the
present paper therefore gives a second, character-theoretic proof of Mui's
formula.
\end{remark}

\begin{proposition}\label{prop:mono}
Fix $k\ge2$ and write $p_{k,n}=f_{(k)}(n)$. Along odd $n\ge k$ one has
$p_{k,n}\ge\frac1k$ and, for $k\ge3$, $p_{k,n}$ is strictly decreasing; along even
$n\ge k$ one has $p_{k,n}<\frac1k$ and $p_{k,n}$ is strictly increasing. For
$k=2$ and odd $n$, $p_{2,n}=\frac12$.
\end{proposition}

\begin{proof}
Every surviving $J$ satisfies $J<k\le n$, so $\theta-\theta_J>0$ and it increases
with $n$. The surviving residues are $(-1)^J$ times a positive number, and
$J\not\equiv n$; so for odd $n$ all surviving residues are positive and for even
$n$ all are negative. The index set is empty exactly when $n$ is odd and $k=2$.
\end{proof}

\begin{corollary}\label{cor:straddle}
Let $\alpha\vDash k$ with $k\ge2$, and let $m_1$ be the number of parts equal to
$1$. As $n\to\infty$ along a parity class,
\[
  f_\alpha(n)=\frac{P_\alpha}{k!}+\frac{\lambda}{\theta}+O(\theta^{-2}),\qquad
  \lambda=\begin{cases}\dfrac{P_\alpha(k-2+m_1)}{(k-1)!},& n\equiv s,\\[8pt]
  -\dfrac{P_\alpha(k-m_1)}{(k-1)!},& n\not\equiv s.\end{cases}
\]
Hence, for $s\ge2$, the class $n\equiv s$ approaches $P_\alpha/k!$ from above, and
the class $n\not\equiv s$ approaches it from below unless $\alpha=(1^s)$, in which
case it is constant.
\end{corollary}

\begin{proof}
The coefficient of $\theta^{-1}$ in \eqref{eq:main} is
$\sum_{J\not\equiv n}\Gamma_J(\alpha)
=\frac12\bigl(\sum_J\Gamma_J(\alpha)-(-1)^n\sum_J(-1)^J\Gamma_J(\alpha)\bigr)$,
and Theorem~\ref{thm:sumrules} evaluates both sums.
\end{proof}

The approach need not be monotone when $s\ge2$; see Remark~\ref{rem:noalt}.

\section{The residues in closed form}\label{sec:respoly}

\subsection{A Beta representation}

For $1\le J\le k-1$ put $K:=k-1-J$ and
\[
  \mathcal G(y):=\sum_{T=J}^{k-1}\frac{(-1)^{T-J}(T+1)!\;y^{k-T-1}(1+y)^{T-1}}
  {(k-1-T)!\,(T-J)!\,(J+T+1)!},
\]
a polynomial in $y$.

\begin{lemma}\label{lem:pair}
$L_A(\Psi)=[y^k]\{\Psi(y)\,\mathcal G(y)\}$ for every polynomial $\Psi$, and
\[
  \mathcal G(y)=\frac{(1+y)^{J-1}}{K!\,(J-1)!}\int_0^1u^{J+1}(1-u)^{J-1}
  \bigl((1-u)y-u\bigr)^K\,du .
\]
\end{lemma}

\begin{proof}
The first claim follows from
$[y^{T+1}]\{(1+y)^{T-1}y^e\}=[y^{k-e}]\{y^{k-T-1}(1+y)^{T-1}\}$. For the second,
write $T=J+t$ and use
$\frac{(J+t+1)!}{(2J+t+1)!}=\frac1{(J-1)!}\int_0^1u^{J+t+1}(1-u)^{J-1}du$; then
\[
  \mathcal G(y)=\frac{(1+y)^{J-1}}{(J-1)!}\int_0^1u^{J+1}(1-u)^{J-1}
  \sum_{t=0}^K\frac{(-u)^t(1+y)^ty^{K-t}}{(K-t)!\,t!}\,du,
\]
and the sum is $\bigl(y-u(1+y)\bigr)^K/K!$.
\end{proof}

Write $\rf{u}{m}=u(u+1)\cdots(u+m-1)$ for the rising factorial, let
$\Delta$ be the forward difference, and put
\[
  G_{k,J}(u):=(u)_{J+1}\,\rf{(k+1-u)}{J-1}
  =(J+1)!\,(J-1)!\binom{u}{J+1}\binom{k+J-1-u}{J-1}
\]
and $\pi_{k,J}:=\Delta^{J-1}G_{k,J}$.
Thus $\pi_{k,J}$ is a polynomial of degree $J+1$.

\begin{proposition}\label{prop:E}
For $1\le J\le k-1$ and $0\le e\le k$,
\[
  L_A(y^e)=\frac{(-1)^e\,\pi_{k,J}(e)}{(J-1)!\,(J+k)!}.
\]
\end{proposition}

\begin{proof}
By Lemma~\ref{lem:pair}, $L_A(y^e)=[y^{k-e}]\mathcal G$. Expanding
$((1-u)y-u)^K$ and $(1+y)^{J-1}$ and integrating with
$\int_0^1u^{J+1+K-r}(1-u)^{J-1+r}du=\frac{(J+K+1-r)!\,(J-1+r)!}{(J+k)!}$ gives
\[
  L_A(y^e)=\frac{1}{K!\,(J-1)!\,(J+k)!}\sum_{r}(-1)^{K-r}\binom Kr
  \binom{J-1}{k-e-r}(J+K+1-r)!\,(J-1+r)!.
\]
Substitute $r=k-e-j$. Then
$\binom Kr(J+K+1-r)!(J-1+r)!=K!\,(K-r+J+1)_{J+1}\,\rf{(r+1)}{J-1}=K!\,G_{k,J}(e+j)$;
this expression vanishes for $r\in[K+1,K+J+1]$ and for $r\in[-J+1,-1]$, so the sum
may be taken over $0\le j\le J-1$. The sign is
$(-1)^{K-r}=(-1)^{e+j+J+1}$, and
$\sum_{j}(-1)^j\binom{J-1}{j}G(e+j)=(-1)^{J-1}\Delta^{J-1}G(e)$.
\end{proof}

\begin{proposition}\label{prop:pitop}
$\pi_{k,J}$ has degree $J+1$, with
\[
  [e^{J+1}]\pi_{k,J}=\frac{(-1)^{J+1}(2J)!}{(J+1)!},\qquad
  [e^{J}]\pi_{k,J}=\frac{(-1)^J(2J)!\,\bigl((J-1)k+J\bigr)}{2J\cdot J!},
\]
and $e(e-1)$ divides $\pi_{k,J}(e)$.
\end{proposition}

\begin{proof}
$G_{k,J}(u)=(-1)^{J-1}\bigl[u^{2J}-Au^{2J-1}+\cdots\bigr]$ with
$A=\binom{J+1}{2}+(J-1)(k+1)+\binom{J-1}{2}$. In the falling-factorial basis its
top coefficients are $(-1)^{J-1}$ and $(-1)^{J-1}(J-1)(J-k)$, and
$\Delta^{J-1}(u)_m=(m)_{J-1}\,(u)_{m-J+1}$; reading off monomial
coefficients gives the two formulas. Divisibility by $e(e-1)$ holds because
$L_A(y^e)$ involves $\binom{T-1}{e-2}$, which vanishes for $e\in\{0,1\}$.
\end{proof}

\subsection{The two-variable form}

\begin{theorem}\label{thm:twovar}
For $1\le J\le k-1$ the residue $\Gamma_J(\alpha)=2\Res_{\theta_J}\cA$ is given by
\eqref{eq:Gamma2var}.
\end{theorem}

\begin{proof}
By Proposition~\ref{prop:E},
$\Gamma_J=\frac{2P_\alpha(2J+1)}{(J-1)!(J+k)!}\sum_e\phi_e(-1)^e\pi_{k,J}(e)$, and
$\sum_e\phi_e(-1)^ey^e=\Phi_\alpha(-y)=\prod_i(1-y^{a_i})$. Writing $E$ for the
shift $Ef(u)=f(u+1)$, this says
\[
  \Gamma_J(\alpha)=\frac{2P_\alpha(2J+1)}{(J-1)!\,(J+k)!}
  \Bigl[\prod_{i=1}^s\bigl(1-E^{a_i}\bigr)\pi_{k,J}\Bigr](0).
\]
Put $M=k+J-1$ and $z=(1+x)/(1+y)$. Then
$G_{k,J}(u)=(J+1)!(J-1)!\,[x^{J+1}y^{J-1}]\{(1+y)^Mz^u\}$, and both $\Delta$ and
$E$ act on $z^u$ by scalars: $\Delta z^u=(z-1)z^u$ and $E^az^u=z^az^u$. Hence
\[
  \Bigl[\prod_i(1-E^{a_i})\pi_{k,J}\Bigr](0)=(J+1)!(J-1)!\,[x^{J+1}y^{J-1}]
  \Bigl\{(1+y)^M(z-1)^{J-1}\prod_i(1-z^{a_i})\Bigr\}.
\]
Since $z-1=(x-y)/(1+y)$ and $1-z^a=\bigl((1+y)^a-(1+x)^a\bigr)/(1+y)^a$, all
powers of $1+y$ cancel, and \eqref{eq:Gamma2var} follows.
\end{proof}

\subsection{The box polynomial and the factorial-moment form}

Let $[a]_q=1+q+\cdots+q^{a-1}$ and
$B_\alpha(q):=\prod_{i=1}^s[a_i]_q$. The coefficient of $q^r$ in $B_\alpha$ is the
number of points of the box $\prod_i\{0,\dots,a_i-1\}$ with coordinate sum $r$,
so
\begin{equation}\label{eq:boxlaw}
  B_\alpha(q)=\Bigl(\prod_ia_i\Bigr)\E\bigl[q^{X_\alpha}\bigr]
  =\Bigl(\prod_ia_i\Bigr)\sum_{m\ge0}\E\binom{X_\alpha}{m}(q-1)^m .
\end{equation}

\begin{proposition}\label{prop:boxfact}
With $X=1+x$ and $Y=1+y$,
\[
  (X-Y)^{J-1}\prod_{i=1}^s\bigl(Y^{a_i}-X^{a_i}\bigr)
  =(-1)^s(X-Y)^{J+s-1}X^{k-s}B_\alpha(Y/X).
\]
\end{proposition}

\begin{proof}
$Y^a-X^a=(Y-X)X^{a-1}[a]_{Y/X}$.
\end{proof}

\begin{proof}[Proof of Theorem~\ref{thm:moment}]
By Theorem~\ref{thm:twovar}, Proposition~\ref{prop:boxfact} and
\eqref{eq:boxlaw}, it suffices to compute, for each $m$,
\begin{align*}
  &[x^{J+1}y^{J-1}]\Bigl\{(-1)^s(X-Y)^{J+s-1}X^{N}\Bigl(\frac{Y-X}{X}\Bigr)^m\Bigr\}\\
  &\qquad=(-1)^{s+m}[x^{J+1}y^{J-1}]\bigl\{(x-y)^{J+s-1+m}(1+x)^{N-m}\bigr\}.
\end{align*}
The power $y^{J-1}$ must come from $(x-y)^{J+s-1+m}$, and the corresponding
term is
\[
  (-1)^{J-1}\binom{J+s+m-1}{s+m}x^{s+m}y^{J-1};
\]
the remaining coefficient $[x^{J+1-s-m}](1+x)^{N-m}$ equals $\binom{N-m}{D-m}$. This vanishes for $m>D$, and
$P_\alpha\prod_ia_i=\prod_ia_i!$ gives \eqref{eq:moment}.

The factorial moments $\E\binom{X_\alpha}{m}$ are polynomials in the moments of
$X_\alpha$, hence in its cumulants $\kappa_j$. If $U$ is uniform on
$\{0,\dots,a-1\}$, then
\[
  \log\E e^{tU}=\log\frac{e^{at}-1}{at}-\log\frac{e^t-1}{t}
  =\sum_{j\ge1}\gamma_j\,(a^j-1)\,t^j,\qquad
  \gamma_j:=[v^j]\log\frac{e^v-1}{v}.
\]
Since $\log\frac{e^v-1}{v}-\frac v2=\log\frac{\sinh(v/2)}{v/2}$ is even,
$\gamma_1=\frac12$ and $\gamma_j=0$ for odd $j\ge3$, while
$\gamma_{2r}=\frac{B_{2r}}{2r\,(2r)!}\neq0$. By additivity of cumulants,
\begin{equation}\label{eq:cumulants}
  \kappa_1(X_\alpha)=\frac{k-s}{2},\qquad
  \kappa_{2r}(X_\alpha)=(2r)!\,\gamma_{2r}\,\bigl(p_{2r}(\alpha)-s\bigr),\qquad
  \kappa_{2r+1}(X_\alpha)=0\ (r\ge1),
\end{equation}
and only moments of order at most $D$ enter \eqref{eq:moment}. This proves the
dependence statement.

For $J=s-1$ we have $D=0$ and only $m=0$ survives, giving
$\Gamma_{s-1}=\frac{2(2s-1)s!\prod a_i!}{(k+s-1)!}\binom{2s-2}{s}$, which is the
stated value. For $J=s$ we have $D=1$ and $\E X_\alpha=N/2$; since
$\binom{2s}{s+1}=\frac{2s}{s+1}\binom{2s-1}{s}$, the bracket equals
$\binom{2s-1}{s}\bigl(N-\frac{sN}{s+1}\bigr)=\binom{2s-1}{s}\frac{N}{s+1}$, and the
sign is $(-1)^{2s-1}=-1$. Simplifying gives the stated value of $\Gamma_s$.
\end{proof}

\begin{proof}[Proof of Theorem~\ref{thm:main}]
The reduced form is Theorem~\ref{thm:parity} together with
Theorem~\ref{thm:twovar}. If $J<s-1$ then $D<0$ and \eqref{eq:moment} is an
empty sum; equivalently, each factor $(1+y)^{a}-(1+x)^{a}$ is divisible by
$y-x$, so the brace in \eqref{eq:Gamma2var} is divisible by $(x-y)^{J+s-1}$ and
has no monomial of total degree $2J<J+s-1$. The signs of $\Gamma_{s-1}$ and
$\Gamma_s$ are read off from Theorem~\ref{thm:moment}.
\end{proof}

The vanishing $\Gamma_J=0$ for $J<s-1$ is \cite[Prop.~5.8]{FR15}; the argument above
is a new proof of it.

\section{Exceptional residues}\label{sec:structure}

A residue $\Gamma_J(\alpha)$ with $J\ge s-1$ is permitted by the parity law, and
its vanishing removes a further factor from the reduced denominator. By
Theorem~\ref{thm:moment} this cannot happen for $J\in\{s-1,s\}$. For $J=s+1$ and
$J=s+2$ the criterion involves $\kappa_2$ only, hence $p_2$ only.

\begin{proof}[Proof of Theorem~\ref{thm:linear}]
Write $\mu=\E X_\alpha=N/2$ and $\kappa=\kappa_2(X_\alpha)=(p_2-s)/12$. By the
symmetry of $X_\alpha$ about $\mu$,
\[
  \E\binom{X_\alpha}{2}=\frac{\kappa+\mu^2-\mu}{2},\qquad
  \E\binom{X_\alpha}{3}=\frac{3\kappa(\mu-1)+\mu(\mu-1)(\mu-2)}{6}.
\]
For $J=s+1$ ($D=2$) the sum in \eqref{eq:moment} is
\begin{align*}
  &\binom{2s}{s}\binom N2-\binom{2s+1}{s+1}(N-1)\mu+\binom{2s+2}{s+2}\E\binom{X_\alpha}{2}\\
  &\qquad=\binom{2s}{s}\frac{(s+1)(2s+1)\,p_2-\bigl[3(s-1)k^2+6(2s+1)k-s(s+1)(s+5)\bigr]}
  {12(s+1)(s+2)},
\end{align*}
and for $J=s+2$ ($D=3$) the sum is
\[
  \binom{2s+1}{s}\frac{(k-s-2)\bigl[(2s+3)\,p_2-3k(k+2)+s(s+3)\bigr]}{12(s+2)(s+3)} .
\]
Both are routine consequences of the binomial identities
$\binom{2s+m+1}{s+m+1}=\binom{2s+m}{s+m}\frac{2s+m+1}{s+m+1}$. Inserting the
prefactor of \eqref{eq:moment} gives the two displayed formulas, and the
constants are nonzero on the admissible ranges ($k\ge s+3$ when $J=s+2$).
\end{proof}

\begin{remark}\label{rem:noalt}
Theorem~\ref{thm:linear} shows that the sign of $\Gamma_{s+1}$ and $\Gamma_{s+2}$
is decided by the position of $p_2(\alpha)$ relative to a threshold: the pattern
$\operatorname{sign}\Gamma_J=(-1)^{J-s+1}$ suggested by the two lowest residues
holds for $J\in\{s+1,s+2\}$ exactly when $p_2(\alpha)>p_2^{(\cdot)}(k,s)$. The first
failure is $\alpha=(2,2)$ at $J=3$, where $p_2=8<\frac{42}{5}=p_2^{(1)}(4,2)$ and
$\Gamma_3((2,2))=-\frac1{15}$. For $s=1$, by contrast, all residues alternate
(Proposition~\ref{prop:coal}), which is why Proposition~\ref{prop:mono} has no
analogue for $s\ge2$.
\end{remark}

\begin{example}\label{ex:census}
Table~\ref{tab:census} lists every partition $\lambda$ of every $k\le16$ with
$\Gamma_J(\lambda)=0$ for some $J\in\{s+1,s+2\}$. Every row is a level set of
$p_2$ at fixed $(k,s,J)$, as Theorem~\ref{thm:linear} predicts.
\end{example}

\begin{table}[ht]
\centering\small
\renewcommand{\arraystretch}{1.1}
\begin{tabular}{@{}llc|llc@{}}
\toprule
$\lambda$ & $(k,s,J)$ & $p_2$ & $\lambda$ & $(k,s,J)$ & $p_2$\\
\midrule
$(3,2,1)$ & $(6,3,5)$ & $14$ & $(5,3,3,3),\ (4,4,4,2)$ & $(14,4,5)$ & $52$\\
$(3,3,1)$ & $(7,3,5)$ & $19$ & $(7,5,3)$ & $(15,3,5)$ & $83$\\
$(5,4)$ & $(9,2,4)$ & $41$ & $(5,5,4,1)$ & $(15,4,6)$ & $67$\\
$(3,3,2,1)$ & $(9,4,5)$ & $23$ & $(5,4,3,3)$ & $(15,4,5)$ & $59$\\
$(5,5)$ & $(10,2,4)$ & $50$ & $(7,6,3)$ & $(16,3,5)$ & $94$\\
$(5,3,2)$ & $(10,3,5)$ & $38$ & $(7,3,3,3),\ (5,5,5,1)$ & $(16,4,6)$ & $76$\\
$(4,2,2,2),\ (3,3,3,1)$ & $(10,4,5)$ & $28$ & $(5,4,3,2,2),\ (4,4,4,3,1)$ & $(16,5,6)$ & $58$\\
$(3,3,2,1,1,1)$ & $(11,6,8)$ & $25$ & $(5,4,2,2,2,1),\ (5,3,3,3,1,1),$ & $(16,6,8)$ & $54$\\
$(6,3,3),\ (5,5,2)$ & $(12,3,5)$ & $54$ & $\quad(4,4,4,2,1,1)$ & &\\
$(4,2,2,2,1,1),\ (3,3,3,1,1,1)$ & $(12,6,8)$ & $30$ & $(4,2^4,1^4),\ (3^3,2,1^5)$ & $(16,9,11)$ & $36$\\
\bottomrule
\end{tabular}
\caption{The $28$ pairs $(\lambda,J)$ with $k\le16$, $J\in\{s+1,s+2\}$ and
$\Gamma_J(\lambda)=0$.}
\label{tab:census}
\end{table}

\begin{remark}\label{rem:arith}
Since $a^2\equiv a\pmod 2$, every $\alpha\vDash k$ has $p_2(\alpha)\equiv k\pmod2$,
and $p_2$ ranges over a subset of $[r(q+1)^2+(s-r)q^2,\,(k-s+1)^2+s-1]$, where
$k=qs+r$ with $0\le r<s$. So an exceptional $\alpha$ with $J\in\{s+1,s+2\}$ exists
only if the relevant threshold is an integer, congruent to $k$ modulo $2$, lying
in this interval and attained by a composition of $k$ into $s$ parts. Deciding for
which $k$ this happens is an arithmetic problem about the quadratics of
Theorem~\ref{thm:linear}. For $J\ge s+3$ the criterion involves $p_4$ as well
(through $\kappa_4$), and for general $J$ it involves $p_2,p_4,\dots,p_{2\lfloor D/2\rfloor}$.
\end{remark}

\section{Identities for the residues}\label{sec:identities}

\begin{theorem}\label{thm:sumrules}
Let $\alpha\vDash k$ with $k\ge2$, and let $m_1$ be the number of parts equal to
$1$. Then
\[
  \sum_{J=1}^{k-1}\Gamma_J(\alpha)=\frac{2P_\alpha(m_1-1)}{(k-1)!},\qquad
  \sum_{J=1}^{k-1}(-1)^J\Gamma_J(\alpha)=\frac{(-1)^{s+1}2P_\alpha}{(k-2)!}.
\]
\end{theorem}

\begin{proof}
Since $\cB$ is the sum of its principal parts, which lie at
$\theta_1,\dots,\theta_{k-1}$, we have
$\sum_J\Res_{\theta_J}\cB=\lim_{\theta\to\infty}\theta\cB(\theta)$. In \eqref{eq:B}
only summands whose product has a single factor survive this limit, which forces
$i=k-1$ and then $j=0$; that summand is $P_\alpha c_0/(k-2)!$ with
$c_0=(-1)^s$. By Proposition~\ref{prop:resid},
$(-1)^J\Gamma_J=-2\Res_{\theta_J}\cB$, which gives the second identity. For the
first, $\sum_J\Res_{\theta_J}\cA=\lim_{\theta\to\infty}\theta(\cA-P_\alpha/k!)$, and
in \eqref{eq:A} only $i=k$ survives, with $j\in\{k-1,k\}$, $c_k=1$ and
$c_{k-1}=-m_1$; the limit is $P_\alpha(m_1-1)/(k-1)!$.
\end{proof}

For a partition $\lambda\vdash k$ let
$N_\lambda=k!/\bigl(\prod_i\lambda_i!\prod_jm_j(\lambda)!\bigr)$ be the number of
set partitions of $[k]$ of type $\lambda$, and write $\Gamma_J(\lambda)$ for the
common value on compositions with parts $\lambda$. The law of the set partition
of $[k]$ cut out by the cycles of $\sigma\tau$ is invariant under relabelling
$[k]$, so the probability that it equals a given set partition of type $\lambda$
is $f_\lambda(n)$.

\begin{theorem}\label{thm:lattice}
For $k\ge2$ and $1\le J\le k-1$,
\[
  \sum_{\lambda\vdash k}N_\lambda\,\Gamma_J(\lambda)=0,\qquad
  \sum_{\lambda\vdash k}(-1)^{\ell(\lambda)}N_\lambda\,\Gamma_J(\lambda)
  =-\theta_J\,\Gamma_J\bigl((k)\bigr).
\]
\end{theorem}

\begin{proof}
By \eqref{eq:Gamma2var} both sums equal
$\frac{2(2J+1)(J+1)!}{(J+k)!}[x^{J+1}y^{J-1}]\{(x-y)^{J-1}W_\pm\}$, where
\[
  W_\pm=\sum_{\Pi}(\pm1)^{|\Pi|}\prod_{b\in\Pi}(|b|-1)!\,(Y^{|b|}-X^{|b|}),
\]
the sum running over set partitions $\Pi$ of $[k]$, with $X=1+x$, $Y=1+y$. By the exponential formula,
\[
  W_\pm=k!\,[t^k]\exp\Bigl(\pm\sum_{b\ge1}\frac{(Y^b-X^b)t^b}{b}\Bigr)
  =k!\,[t^k]\Bigl(\frac{1-Xt}{1-Yt}\Bigr)^{\pm1},
\]
so $W_+=k!\,Y^{k-1}(Y-X)$ and $W_-=k!\,X^{k-1}(X-Y)$. In the first case the brace
is $-k!(x-y)^J(1+y)^{k-1}$, whose $x$-degree is at most $J$, so the coefficient
vanishes. In the second it is $k!(x-y)^J(1+x)^{k-1}$, whose coefficient is
$k!(-1)^{J-1}J\binom{k-1}{J}$; comparing with Proposition~\ref{prop:coal} gives
$-\theta_J\Gamma_J((k))$.
\end{proof}

The same computation applies to \emph{weak} separation \cite{BDMS14}: $\rho$ is
weakly $\alpha$-separated if no cycle meets two different blocks. Let
$g_\alpha(n)$ be the probability that $\sigma\tau$ is weakly
$\alpha$-separated.

\begin{corollary}\label{cor:weak}
For $\alpha\vDash k$ with $s\ge2$ parts and $n\ge k$,
\[
  g_\alpha(n)=\frac{\prod_ia_i!}{k!}\Bigl(1+
  \sum_{\substack{1\le J\le k-1\\ J\not\equiv n\,(2)}}
  \frac{2(2J+1)(J+1)!\,k!}{(J+k)!}\binom{J+s-1}{s-2}\binom{k-s}{J+1-s}
  \frac{1}{\theta-\theta_J}\Bigr).
\]
In particular all residues of $g_\alpha$ are nonnegative, they depend on $\alpha$
only through $(k,s,\prod_ia_i!)$, and $g_\alpha(n)$ decreases to
$\prod_ia_i!/k!$ along each parity class.
\end{corollary}

\begin{proof}
The event is the disjoint union of the strong separation events for the set
partitions $\Pi$ of $[k]$ refining $\{B_1,\dots,B_s\}$. Summing
\eqref{eq:Gamma2var} over such $\Pi$ factorises over the blocks, and the
computation in the proof of Theorem~\ref{thm:lattice} gives, for a block of size
$a$, the factor $a!\,Y^{a-1}(Y-X)$. Hence the residue is
$\frac{2(2J+1)(J+1)!\prod a_i!}{(J+k)!}[x^{J+1}y^{J-1}]\{(-1)^s(x-y)^{J+s-1}(1+y)^{k-s}\}$,
and the coefficient is $\binom{J+s-1}{J+1}\binom{k-s}{J+1-s}$. The constant term
is $\frac1{k!}\sum_\Pi\prod_{b}(|b|-1)!=\prod_ia_i!/k!$.
\end{proof}

\begin{theorem}\label{thm:resrec}
For $\alpha\vDash k$ and $1\le J\le k-2$,
\[
  \bigl(\theta_{k-1}-\theta_J\bigr)\Gamma_J(\alpha)
  =\sum_{h:\,a_h\ge2}a_h(a_h-1)\,\Gamma_J(\alpha-\delta_h).
\]
\end{theorem}

\begin{proof}
Put $F_\alpha(X,Y)=(X-Y)^{J-1}\prod_i(Y^{a_i}-X^{a_i})$ and
$V(\alpha)=[x^{J+1}y^{J-1}]F_\alpha$. Since $\theta_{k-1}-\theta_J=(k-1-J)(k+J)$
and $a_h(a_h-1)P_{\alpha-\delta_h}=a_hP_\alpha$, the claim is equivalent to
$(k-1-J)V(\alpha)=\sum_ha_hV(\alpha-\delta_h)$, where parts equal to $1$
contribute nothing. The operator $\partial_X+\partial_Y$ kills $(X-Y)^{J-1}$ and
maps $Y^a-X^a$ to $a(Y^{a-1}-X^{a-1})$, so
$(\partial_X+\partial_Y)F_\alpha=\sum_ha_hF_{\alpha-\delta_h}$. On the other hand
$F_\alpha$ is homogeneous of degree $k+J-1$, so Euler's relation gives
$(\partial_x+\partial_y)F_\alpha+(x\partial_x+y\partial_y)F_\alpha=(k+J-1)F_\alpha$.
Taking $[x^{J+1}y^{J-1}]$, the term $x\partial_x+y\partial_y$ contributes
$2J\,V(\alpha)$, and hence
$[x^{J+1}y^{J-1}](\partial_x+\partial_y)F_\alpha=(k-1-J)V(\alpha)$.
\end{proof}

\section{The hyperbolic form of the reflection}\label{sec:hyp}

The reflection $x\mapsto1-x$ of Lemma~\ref{lem:reflect} becomes transparent in a
hyperbolic coordinate. Put $\zeta=q/p=-x/(1-x)$; the normalisation $p-q=1$ reads
$p=1/(1-\zeta)$, and $x\mapsto1-x$ sends $\zeta\mapsto\zeta^{-1}$. Writing
$\zeta=e^{-2w}$ one finds $p=e^w/(2\sinh w)$, $q=e^{-w}/(2\sinh w)$, and
\begin{equation}\label{eq:hyp}
  \psi_m=\frac{1}{(2\sinh w)^{m-1}}\cdot\frac{\sinh(mw)}{\sinh w},
\end{equation}
while the reflection is $w\mapsto-w$. The second factor is even in $w$, so
Lemma~\ref{lem:reflect} is the oddness of $\sinh$. On the line
$w=\nu+\frac{i\pi}{2}$, $\nu\in\mathbb R$, one has $x=(1+e^{2\nu})^{-1}$ and
$dx=-\frac12\operatorname{sech}^2\nu\,d\nu$, so that
\[
  N(\rho)=\frac{(n-1)!}{2}\int_{-\infty}^{\infty}\prod_c\psi_{\ell_c}\,
  \operatorname{sech}^2\nu\,d\nu ,
\]
with the reflection acting as $\nu\mapsto-\nu$ on the whole real line.

The factor $\sinh(mw)/\sinh w$ is the character of the irreducible
$\mathfrak{sl}_2$-module $V_{(m-1)/2}$ of spin $(m-1)/2$ evaluated at $e^{wH}$,
and $(2\sinh w)^{-2}=pq$. Decomposing
$\bigotimes_cV_{(\ell_c-1)/2}=\bigoplus_JV_J^{\oplus M_J(\rho)}$ by the
Clebsch--Gordan rule, \eqref{eq:hyp} gives an expansion with nonnegative
integer coefficients,
\begin{equation}\label{eq:cg}
  \prod_c\psi_{\ell_c}=\sum_{J}M_J(\rho)\,(pq)^{\frac{n-r(\rho)}{2}-J}\,\psi_{2J+1},
\end{equation}
where $J$ runs over $\{\frac{n-r}{2},\frac{n-r}{2}-1,\dots\}\cap\frac12\Z_{\ge0}$.
We integrate \eqref{eq:cg} term by term, using
\[
  \int_0^1(pq)^M\psi_{2J+1}\,dx=\frac{2(-1)^MM!\,(M+2J+1)!}{(2M+2J+2)!}
\]
for integer $J$, and $0$ for half-integer $J$. This gives an exact expansion of
$f_\alpha(n)$ over the spin content of the separated class:
\begin{equation}\label{eq:spin}
  f_\alpha(n)=\frac{2}{(n-1)!}\sum_{\substack{r\ge1\\ r\equiv n\,(2)}}
  \frac{1}{(2u+2)!}\sum_{J=0}^{u}(-1)^{u-J}(u-J)!\,(u+J+1)!\;m_{J,r},
  \qquad u=\frac{n-r}{2},
\end{equation}
where $m_{J,r}=\sum_\rho M_J(\rho)$ over the strongly $\alpha$-separated $\rho$
with $r$ cycles. Since
$(-1)^{u-J}(u-J)!(u+J+1)!=(2J+1)\prod_{0\le j\le u,\,j\ne J}(\theta_J-\theta_j)$ by
Lemma~\ref{lem:respr}, the numbers $\theta_J=J(J+1)$ and $2J+1$ of
Theorem~\ref{thm:main} appear here as the Casimir eigenvalue and the dimension of
$V_J$. In \eqref{eq:spin} every $m_{J,r}$ is a nonnegative integer, so all
cancellation comes from the alternating universal weights. We do not know how to
deduce the parity law from \eqref{eq:spin} directly; doing so would require
control of $m_{J,r}$ as a function of $n$.

\section{Open problems}\label{sec:open}

\begin{problem}[exceptional residues]\label{prob:exc}
Describe the set of $(\alpha,J)$ with $J\ge s+1$ and $\Gamma_J(\alpha)=0$. For
$J\in\{s+1,s+2\}$, determine the set of $k$ for which some composition of $k$ into
$s$ parts attains the threshold of Theorem~\ref{thm:linear}.
\end{problem}

\begin{problem}[other conjugacy classes]\label{prob:mu}
The hook collapse of Lemma~\ref{lem:int} requires only one factor to be an
$n$-cycle: for $\mu\vdash n$, the number of pairs $(\sigma,\tau)\in\Cyc_n\times C_\mu$
with $\sigma\tau=\rho$ is
$\frac{|C_\mu|}{n}\sum_j(-1)^j\chi^{(n-j,1^j)}(\rho)\chi^{(n-j,1^j)}(\mu)/\binom{n-1}{j}$.
Determine the reduced form of the corresponding separation probabilities, for
instance for $\mu=(n-a,1^a)$ with $a\ge1$ fixed.
\end{problem}

\part{Two cycles of fixed length}

\section{Outline and notation}\label{kc:sec:outline}

We keep the notation of \S\ref{sec:introk}.

\subsection{Outline of the argument}

The Frobenius formula gives
\[
  z_\rho\,\PP[\pi\in C_\rho]=\sum_{\lambda\vdash n}\frac{\chi^\lambda(\cC_k)^2\,\chi^\lambda(\rho)}{f^\lambda},
  \qquad z_\rho=n!/|C_\rho| .
\]
When $k=n$ only the hooks contribute, which is how Lemma~\ref{lem:int} was
proved in Section~\ref{sec:hook}. For $k<n$ there is no such vanishing: every $\lambda\vdash n$ can contribute, and the sum has $p(n)$ terms
with no visible structure in $n$. This is the reason we condition on supports
instead.

Conditionally on $(A,B)$, the points outside $U=A\cup B$ are fixed by $\pi$, and
the law of $\pi|_U$ depends on $(A,B)$ only through $M=|I|$. To describe that law,
let $\beta_\sigma$ and $\beta_\tau$ be the cyclic orders induced on $I$ by $\sigma$ and
by $\tau$, and put $\eta:=\beta_\sigma\beta_\tau$. Let $g_\sigma$ send a point of
$A\setminus B$ to the first element of $I$ strictly after it along $\sigma$, and let
$g_\tau$ send a point of $B\setminus A$ to the last element of $I$ strictly before it
along $\tau$. Lemma~\ref{kc:lem:gluing} shows that $\eta$ is the contraction of $\pi$
to $I$, that the cycles of $\pi|_U$ are in bijection with those of $\eta$, and that
the cycle sitting at a $\eta$-orbit $\cO$ is precisely
$\cO\sqcup g_\sigma^{-1}(\cO)\sqcup g_\tau^{-1}(\cO)$.
Proposition~\ref{kc:prop:indep} then shows that $\eta$ is distributed as a product
of two independent uniform full $m$-cycles, and that $g_\sigma$, $g_\tau$ and $\eta$
are mutually independent. The law of the insertion maps is computed in
Lemma~\ref{kc:lem:insertion}: for any $s$ points of $A\setminus B$ and any $h$,
\[
  \PP\bigl[g_\sigma|_S=h\bigr]=\frac{(m-1)!\prod_{c\in I}s_c!}{(s+m-1)!},\qquad s_c=|h^{-1}(c)|,
\]
independently of how many private points there are. So the problem for fixed $k$
is the classical problem for two full cycles at the bounded size $m\le k$, coupled
to insertion randomness which is explicit, independent, and blind to $k$.

The evaluation of $q_{k,m}(\nu)$ then proceeds in two steps. Conditionally on
$\eta$, the insertion counts are P\'olya distributed, and this gives $q_{k,m}(\nu)$
as a sum over $\mu\vdash m$ of two-full-cycle connection coefficients
(Proposition~\ref{kc:prop:first}). That sum collapses: Boccara's law for $\eta$ is
multiplicative over the cycles of $\eta$ once the integral over $x$ is taken
outside, so the exponential formula applies and the partition sum is replaced by a
single coefficient extraction (Theorem~\ref{kc:thm:collapse}). The resulting
generating function depends on the two insertion variables $u,v$ only through
$u+v$ and $uv$; hence the balanced extraction $[u^av^a]$ reduces to one binomial
coefficient (Lemma~\ref{kc:lem:balanced}), and what remains of the integral over $x$
is evaluated in Lemma~\ref{kc:lem:Tm}, in the two forms \eqref{kc:eq:Tm} and
\eqref{kc:eq:Tm2}. Theorem~\ref{kc:thm:main} follows.

For the marked-point law we use that $\pi$ is conjugation-invariant, which reduces
Theorem~\ref{kc:thm:marked} to Theorem~\ref{kc:thm:local} together with a count for
uniform random set partitions. The localisation is used again in
\S\ref{kc:sec:twopoint} to prove Theorem~\ref{kc:thm:twopoint}, where the local
constants are computed from the insertion law and from $P_2$. Finally,
\S\ref{kc:sec:threshold} isolates the kernel $\kappa$ and proves
Theorem~\ref{kc:thm:kernel}; the exact evaluations of $\kappa(1)$ come from the
factorial moments of the hypergeometric law of $M$, and the limit from dominated
convergence applied to the resulting alternating sum.

\subsection{Notation}

We write $\Cyc(X)$ for the set of cyclic permutations with support exactly $X$,
so that $|\Cyc(X)|=(|X|-1)!$ when $X\neq\varnothing$. For a partition or
composition $\mu$ we write $\ell(\mu)$ for its number of parts and
$z_\mu=\prod_ii^{a_i}a_i!$ when $\mu=1^{a_1}2^{a_2}\cdots$, and $\binom xj$ denotes
$(x)_j/j!$, which vanishes for $j<0$ and satisfies $\binom{-1}{j}=(-1)^j$ for
$j\ge0$. For $\rho\in\Sym_n$ we write $\cyc(\rho)$ for its set of cycles and
$\type(\rho)$ for its cycle type. Besides $A$, $B$, $I$, $M$, $U$ and $a$ we use
\[
  A'=A\setminus B,\qquad B'=B\setminus A,\qquad O=[n]\setminus(A\cup B),\qquad
  N=|U|=2k-M,
\]
and the polynomial
\[
  v(\ell,x):=(x-1)^\ell-x^\ell=(-1)^\ell\psi_\ell(x),
\]
with $\psi_\ell$ as in Section~\ref{sec:hook}. Set partitions of $[K]$ are ordered
by refinement, $\Pi\le\Lambda$ meaning that every block of $\Pi$ lies in a block of
$\Lambda$; $\mu(\cdot,\cdot)$ denotes the M\"obius function of that lattice
\cite[\S3.7]{EC1}.

\section{Localisation}\label{kc:sec:local}

\subsection{Support factorisation}

\begin{lemma}\label{kc:lem:support}
The map sending a $k$-cycle to the pair consisting of its support and the cyclic
order it induces there is a bijection onto
$\{k\text{-subsets of }[n]\}\times\{\text{cyclic orders}\}$. Consequently $A$ is
uniform among $k$-subsets of $[n]$ and, given $A$, the cyclic order of $\sigma$ is
uniform and independent of $A$; the same holds for $\tau$, independently of
$\sigma$. Moreover, conditionally on $(A,B)$:
\begin{enumerate}
\item[(i)] every $x\in O$ is a fixed point of $\pi$;
\item[(ii)] the law of $\pi|_U$ depends on $(A,B)$ only through $M$, up to the
evident relabelling of $U$; in particular it does not depend on $n$.
\end{enumerate}
Finally $\PP[M=m]=\binom km\binom{n-k}{k-m}\big/\binom nk$.
\end{lemma}

\begin{proof}
A $k$-cycle is exactly the datum of a $k$-set together with a cyclic order on it,
and a bijection carries a uniform measure to a uniform measure; uniformity on a
product set is precisely independence of the two coordinates.

(i) If $x\in O$ then $\sigma(x)=x=\tau(x)$, so $\pi(x)=\sigma(\tau(x))=x$.

(ii) Let $(A_1,B_1)$ and $(A_2,B_2)$ be pairs of $k$-subsets with
$|A_1\cap B_1|=|A_2\cap B_2|$. The four cells
$(A_i\cap B_i,\ A_i\setminus B_i,\ B_i\setminus A_i,\ [n]\setminus(A_i\cup B_i))$ then have the
same sizes for $i=1,2$, so there is a bijection $g$ of $[n]$ with $g(A_1)=A_2$ and
$g(B_1)=B_2$. Conjugation by $g$ is a bijection from the cyclic permutations of
$A_1$ to those of $A_2$, hence carries the uniform measure to the uniform measure,
and similarly on the $B$ side; and $(g\sigma g^{-1})(g\tau g^{-1})=g(\sigma\tau)g^{-1}$, with
$g(U_1)=U_2$. The last assertion is the law of the overlap of two independent
uniform $k$-subsets of an $n$-set.
\end{proof}

\subsection{Two encodings}

Assume from now on in this section that $m=M\ge1$, and recall $a=k-m$. Let
$\beta_\sigma\in\Cyc(I)$ be the cyclic order induced on $I$ by $\sigma$, so that
$\beta_\sigma(b)$ is the first element of $I$ strictly after $b$ along $\sigma$, and
define $\beta_\tau$ likewise. We encode the two factors with opposite gap
conventions:
\begin{itemize}
\item for $\sigma$, let $w_c$ ($c\in I$) be the word of $A'$-letters immediately
preceding $c$ along $\sigma$, and let $g_\sigma:A'\to I$ be given by $g_\sigma(y)=c$ if
and only if $y\in w_c$; equivalently $g_\sigma(y)$ is the first element of $I$
strictly after $y$ along $\sigma$;
\item for $\tau$, let $u_b$ ($b\in I$) be the word of $B'$-letters immediately
following $b$ along $\tau$, and let $g_\tau:B'\to I$ be given by $g_\tau(x)=b$ if and
only if $x\in u_b$; equivalently $g_\tau(x)$ is the last element of $I$ strictly
before $x$ along $\tau$.
\end{itemize}

\begin{lemma}\label{kc:lem:encoding}
The map $\sigma\mapsto(\beta_\sigma,(w_c)_{c\in I})$ is a bijection from
$\Cyc(I\sqcup A')$ onto the product of $\Cyc(I)$ with the set of ordered
distributions of $A'$ into $m$ lists, and similarly for $\tau$. Consequently
$\beta_\sigma$, $(w_c)$, $\beta_\tau$ and $(u_b)$ are mutually independent and uniform;
in particular $g_\sigma$ and $g_\tau$ are independent of one another and of the pair
$(\beta_\sigma,\beta_\tau)$.
\end{lemma}

\begin{proof}
Given $(\beta_\sigma,(w_c))$, one recovers the cyclic word of $\sigma$ by reading, for
each $c\in I$ in $\beta_\sigma$-order, the letters of $w_c$ followed by $c$; and
$\sigma$ determines both components. The counts agree: the number of ways to
distribute $a$ distinct letters into $m$ ordered lists is
$m(m+1)\cdots(m+a-1)=(a+m-1)!/(m-1)!$, and
$(m-1)!\cdot(a+m-1)!/(m-1)!=(k-1)!$. A bijection carries the uniform measure to the
uniform measure, and uniformity on a product set is independence. Independence
of the $\sigma$-data from the $\tau$-data is the independence of $\sigma$ and $\tau$.
\end{proof}

\subsection{The gluing lemma}

\begin{lemma}\label{kc:lem:gluing}
Let $m\ge1$ and put $\eta:=\beta_\sigma\beta_\tau\in\Sym_I$. Then:
\begin{enumerate}
\item[(i)] for $b\in I$, the $\pi$-walk started at $b$ first returns to $I$ at
$\eta(b)$, after exactly $1+|u_b|+|w_{\eta(b)}|$ steps, visiting in between
precisely the letters of $u_b$ in $\tau$-order followed by the letters of
$w_{\eta(b)}$ in $\sigma$-order;
\item[(ii)] $\eta$ is the contraction of $\pi$ to $I$, that is, the permutation
induced on $I$ by following $\pi$ and skipping the points not in $I$;
\item[(iii)] the cycles of $\pi|_U$ are in bijection with the cycles of $\eta$, the
cycle corresponding to a $\eta$-orbit $\cO$ being
$\cO\sqcup g_\tau^{-1}(\cO)\sqcup g_\sigma^{-1}(\cO)$, of length
$|\cO|+|g_\tau^{-1}(\cO)|+|g_\sigma^{-1}(\cO)|$. In particular
$\#\cyc(\pi|_U)=\#\cyc(\eta)$.
\end{enumerate}
\end{lemma}

\begin{proof}
(i) Fix $b\in I$ and let $j\ge1$ be minimal with $\tau^j(b)\in I$, so that
$\tau^j(b)=\beta_\tau(b)$ and $\tau(b),\dots,\tau^{j-1}(b)$ are exactly the letters of
$u_b$. Each of these lies in $B'$ and is therefore fixed by $\sigma$, so
$\pi(\tau^{i-1}(b))=\sigma(\tau^i(b))=\tau^i(b)$ for $1\le i\le j-1$; thus $\pi$ walks
$b\to\tau(b)\to\cdots\to\tau^{j-1}(b)$, using $j-1$ steps and visiting exactly $u_b$.

Now set $c:=\beta_\tau(b)\in I\subseteq A$ and let $l\ge1$ be minimal with
$\sigma^l(c)\in I$, so that $\sigma^l(c)=\beta_\sigma(c)=\eta(b)$ and
$\sigma(c),\dots,\sigma^{l-1}(c)$ lie in $A'$ and are exactly the $A'$-word immediately
preceding $\eta(b)$, namely $w_{\eta(b)}$. One further step gives
$\pi(\tau^{j-1}(b))=\sigma(\tau^j(b))=\sigma(c)$, and for $y\in A'$ we have $\tau(y)=y$ and
hence $\pi(y)=\sigma(y)$, so $\pi$ continues
$\sigma(c)\to\sigma^2(c)\to\cdots\to\sigma^l(c)=\eta(b)$. The total is
$(j-1)+1+(l-1)$ steps, with no intermediate point in $I$; if $j=1$ or $l=1$ the
corresponding word is empty and the count is unchanged.

(ii) is a restatement of (i).

(iii) By (i), two elements of $I$ are $\pi$-co-cyclic if and only if they lie in
the same $\eta$-orbit, and the $\pi$-cycle through $\cO$ contains, besides $\cO$,
exactly the letters $\bigcup_{b\in\cO}u_b$ and $\bigcup_{c\in\cO}w_c$. The words
$u_b$ ($b\in I$) partition $B'$ and the words $w_c$ ($c\in I$) partition $A'$, so
these sets are pairwise disjoint across $\eta$-orbits and exhaust $A'\sqcup B'$;
together with $I$ they exhaust $U$. Finally $y\in w_c$ if and only if
$g_\sigma(y)=c$, and $x\in u_b$ if and only if $g_\tau(x)=b$.
\end{proof}

\begin{remark}\label{kc:rem:fixed}
If $y\in A'$ then $\tau(y)=y$ while $\sigma(y)\neq y$, so $\pi(y)\neq y$;
symmetrically for $B'$. Hence the fixed points of $\pi|_U$ all lie in $I$, and
$q_{k,m}(\nu)=0$ unless $\nu$ has at most $m$ parts equal to $1$. This is the case
$l=m=k$ of the feasibility criterion of \cite{Ber72,Boc80}.
\end{remark}

\subsection{The insertion law}

\begin{lemma}\label{kc:lem:insertion}
Let $m\ge1$. For any $S\subseteq A'$ with $|S|=s$ and any map $h:S\to I$ with fibre
sizes $s_c=|h^{-1}(c)|$,
\begin{equation}\label{kc:eq:insertion}
  \PP\bigl[g_\sigma|_S=h\bigr]=\frac{(m-1)!\prod_{c\in I}s_c!}{(s+m-1)!},
\end{equation}
independently of $|A'|$. The same holds for $g_\tau$.
\end{lemma}

\begin{proof}
By Lemma~\ref{kc:lem:encoding} the words $(w_c)$ are uniform among the
$m^{(a)}:=(a+m-1)!/(m-1)!$ distributions of $A'$ into $m$ ordered lists. Fix $h$.
An extension of $h$ to all of $A'$ is specified by the numbers $t_c\ge0$ of the
remaining $a-s$ letters placed in list $c$, by which letters these are, and by an
ordering of each list. Hence, using
$\sum_{t\ge0}(s+t)!\,y^t/t!=s!\,(1-y)^{-(s+1)}$ and
$\prod_c(1-y)^{-(s_c+1)}=(1-y)^{-(s+m)}$,
\begin{align*}
  \#\{\text{extensions}\}
  &=\sum_{\sum_ct_c=a-s}\frac{(a-s)!}{\prod_ct_c!}\prod_c(s_c+t_c)!
   =(a-s)!\,[y^{a-s}]\prod_c\frac{s_c!}{(1-y)^{s_c+1}}\\
  &=(a-s)!\Bigl(\prod_cs_c!\Bigr)\binom{a+m-1}{s+m-1}.
\end{align*}
Dividing by $m^{(a)}$ and simplifying
$\binom{a+m-1}{s+m-1}(a-s)!=(a+m-1)!/(s+m-1)!$ gives \eqref{kc:eq:insertion}. For
$g_\tau$ one uses the second encoding of Lemma~\ref{kc:lem:encoding}, which is the
same combinatorial object.
\end{proof}

\begin{proposition}\label{kc:prop:indep}
Let $m\ge1$ and define $\Phi:U\to\cyc(\eta)$ by $\Phi(b)=\cO_\eta(b)$ for $b\in I$,
$\Phi(y)=\cO_\eta(g_\sigma(y))$ for $y\in A'$ and $\Phi(x)=\cO_\eta(g_\tau(x))$ for
$x\in B'$, where $\cO_\eta(\cdot)$ denotes the $\eta$-orbit. Then two points of $U$
lie in the same cycle of $\pi$ if and only if they have the same image under
$\Phi$. Moreover $\eta$ is distributed as the product of two independent uniform
full $m$-cycles of $\Sym_I$, and $g_\sigma$, $g_\tau$ and $\eta$ are mutually
independent, with $g_\sigma$ and $g_\tau$ obeying \eqref{kc:eq:insertion}.
\end{proposition}

\begin{proof}
The first assertion is Lemma~\ref{kc:lem:gluing}(iii) together with the description of
the fibres given there. The remaining assertions are Lemma~\ref{kc:lem:encoding}, which
makes $\beta_\sigma$ and $\beta_\tau$ independent uniform elements of $\Cyc(I)$,
combined with Lemma~\ref{kc:lem:insertion}.
\end{proof}

\section{The local constants}\label{kc:sec:constants}

\begin{definition}\label{kc:def:q}
For $0\le m\le k$ and $\nu\vdash N=2k-m$ set
$q_{k,m}(\nu):=\PP\bigl[\type(\pi|_U)=\nu\mid M=m\bigr]$, which by
Lemma~\ref{kc:lem:support}(ii) does not depend on $n$.
\end{definition}

The input from the theory of products of two full cycles is Boccara's formula,
Lemma~\ref{lem:int}. Let $\eta$ be the product of two independent uniform full
$M$-cycles of $\Sym_M$, and let $\rho\in\Sym_M$ have cycle type
$\mu=(\mu_1,\dots,\mu_\ell)$. Since $\mu_1+\dots+\mu_\ell=M$ we have
$\prod_iv(\mu_i,x)=(-1)^M\prod_i\psi_{\mu_i}(x)$, and dividing
Lemma~\ref{lem:int} by $|\cC_M|^2=(M-1)!^2$ gives
\begin{equation}\label{kc:eq:boccara}
  \PP[\eta=\rho]=\frac{(-1)^M}{(M-1)!}\int_0^1\prod_{i=1}^{\ell}v(\mu_i,x)\,dx .
\end{equation}
We write $\gamma(\mu)$ for the number $N(\rho)$ of Lemma~\ref{lem:int}, which
depends only on $\mu$ and vanishes unless $M-\ell(\mu)$ is even
(Lemma~\ref{lem:reflect}). What matters below is that the integrand in
\eqref{kc:eq:boccara} is a product over the cycles of $\rho$. We write $F_\mu$ for the number of ordered
pairs of full $m$-cycles in $\Sym_m$ whose product has cycle type $\mu$, so that
$F_\mu=(m!/z_\mu)\gamma(\mu)$.

\subsection{A first formula, and the collapse}

\begin{proposition}\label{kc:prop:first}
One has $q_{k,0}\bigl((k,k)\bigr)=1$ and $q_{k,0}(\nu)=0$ otherwise. For
$1\le m\le k$ and $a=k-m$,
\begin{equation}\label{kc:eq:first}
  q_{k,m}(\nu)=\frac{(a!)^2}{((k-1)!)^2}\sum_{\mu\vdash m}F_\mu
  \sum_{\substack{\alpha,\gamma\in\Z_{\ge0}^{\ell(\mu)}\\ |\alpha|=|\gamma|=a\\
  \{\mu_i+\alpha_i+\gamma_i\}_i=\nu}}
  \prod_i\binom{\alpha_i+\mu_i-1}{\mu_i-1}\binom{\gamma_i+\mu_i-1}{\mu_i-1},
\end{equation}
the inner sum being over pairs of weak compositions indexed by the cycles of
$\eta$ in any fixed order, subject to an equality of multisets.
\end{proposition}

\begin{proof}
For $m=0$ the supports are disjoint and $\pi|_U$ has type $(k,k)$. Let $m\ge1$. By
Lemma~\ref{kc:lem:encoding} we may enumerate the $((k-1)!)^2$ pairs $(\sigma,\tau)$ as
quadruples $(\beta_\sigma,(w_c);\beta_\tau,(u_b))$. Fix $(\beta_\sigma,\beta_\tau)$ and let
$\mu$ be the cycle type of $\eta$, with orbits $\cO_1,\dots,\cO_\ell$ of sizes
$\mu_1,\dots,\mu_\ell$; there are $F_\mu$ such pairs for each $\mu$. By
Lemma~\ref{kc:lem:gluing}(iii) the cycle lengths of $\pi|_U$ are
$\mu_i+\alpha_i+\gamma_i$, where $\alpha_i=|g_\sigma^{-1}(\cO_i)|$ and
$\gamma_i=|g_\tau^{-1}(\cO_i)|$. Distributing the $a$ letters of $A'$ so that
$\alpha_i$ of them fall in the $\mu_i$ lists indexed by $\cO_i$ can be done in
$\frac{a!}{\prod_i\alpha_i!}\prod_i\alpha_i!\binom{\alpha_i+\mu_i-1}{\mu_i-1}
=a!\prod_i\binom{\alpha_i+\mu_i-1}{\mu_i-1}$ ways, since $\alpha$ distinct letters go
into $\mu$ ordered lists in $(\alpha+\mu-1)!/(\mu-1)!$ ways; the same count applies to
$\gamma$ and $B'$, independently. Dividing by $((k-1)!)^2$ gives \eqref{kc:eq:first}.
\end{proof}

We now remove the sum over $\mu$. For indeterminates $y_1,y_2,\dots$ put
\begin{equation}\label{kc:eq:Phi}
  \Phi_\ell(u,v;y):=\sum_{\alpha,\gamma\ge0}\binom{\alpha+\ell-1}{\ell-1}
  \binom{\gamma+\ell-1}{\ell-1}u^\alpha v^\gamma\,y_{\ell+\alpha+\gamma}
  =\sum_{L\ge\ell}y_L\,[s^{L-\ell}]\bigl((1-us)(1-vs)\bigr)^{-\ell}.
\end{equation}

\begin{theorem}\label{kc:thm:collapse}
Let $m\ge1$, $a=k-m$ and $N=2k-m$. Define $G_L=G_L(z,x,u,v)$ by
\begin{equation}\label{kc:eq:GL}
  \sum_{L\ge1}G_L\,s^L=\log\frac{(1-us)(1-vs)-xzs}{(1-us)(1-vs)-(x-1)zs},
\end{equation}
equivalently $G_L=\bigl((C^L+D^L)-(A^L+B^L)\bigr)/L$, where $A,B$ are the roots of
$T^2-(u+v+xz)T+uv$ and $C,D$ those of $T^2-(u+v+(x-1)z)T+uv$; explicitly,
\begin{equation}\label{kc:eq:GLexp}
  G_L=\sum_{j\ge0}\frac{(-1)^j}{L-j}\binom{L-j}{j}(uv)^j
  \Bigl[\bigl(u+v+(x-1)z\bigr)^{L-2j}-\bigl(u+v+xz\bigr)^{L-2j}\Bigr].
\end{equation}
Then for every $\nu\vdash N$, with $m_L$ the multiplicity of $L$ in $\nu$,
\begin{equation}\label{kc:eq:qint}
  q_{k,m}(\nu)=\frac{(-1)^mm}{\binom{a+m-1}{m-1}^2}\int_0^1[z^mu^av^a]\prod_L\frac{G_L^{m_L}}{m_L!}\,dx .
\end{equation}
\end{theorem}

\begin{proof}
Work conditionally on $M=m$ and consider
\[
  \cQ:=\E\Bigl[\prod_{c\in\cyc(\pi|_U)}y_{|c|}\Bigr]=\sum_\nu q_{k,m}(\nu)\prod_Ly_L^{m_L}.
\]

Condition on $\eta$, of type $\mu$ with orbits $\cO_1,\dots,\cO_\ell$. As in the
proof of Proposition~\ref{kc:prop:first}, the number of distributions of $A'$ with
$|g_\sigma^{-1}(\cO_i)|=\alpha_i$ is $a!\prod_i\binom{\alpha_i+\mu_i-1}{\mu_i-1}$, and the
total over all $\alpha$ is $m^{(a)}=a!\binom{a+m-1}{m-1}$ by Vandermonde's identity.
Hence
$\PP[\alpha\mid\eta]=\prod_i\binom{\alpha_i+\mu_i-1}{\mu_i-1}\big/\binom{a+m-1}{m-1}$, and
$\gamma$ is an independent copy. Since the cycle lengths are $\mu_i+\alpha_i+\gamma_i$,
\eqref{kc:eq:Phi} gives
\[
  \cQ=\frac{1}{\binom{a+m-1}{m-1}^2}\,[u^av^a]\,\E_\eta\Bigl[\prod_{c\in\cyc(\eta)}\Phi_{|c|}(u,v;y)\Bigr].
\]
The weight $\prod_c\Phi_{|c|}$ is multiplicative over the cycles of $\eta$, and by
\eqref{kc:eq:boccara} so is $\PP[\eta=\rho]$ after the integral over $x$
is taken outside. Hence for any $f$,
\begin{align*}
  \E_\eta\Bigl[\prod_cf(|c|)\Bigr]
  &=\frac{(-1)^m}{(m-1)!}\int_0^1\sum_{\rho\in\Sym_m}\prod_c\bigl(v(|c|,x)f(|c|)\bigr)dx\\
  &=(-1)^mm\int_0^1[z^m]\exp\Bigl(\sum_{\ell\ge1}v(\ell,x)f(\ell)\frac{z^\ell}{\ell}\Bigr)dx,
\end{align*}
by the exponential formula \cite[\S II.2]{FS09}
\[
  \sum_{\rho\in\Sym_m}\prod_cg(|c|)=m!\,[z^m]\exp\Bigl(\sum_\ell g(\ell)\frac{z^\ell}{\ell}\Bigr)
\]
and $m!/(m-1)!=m$.

Take $f(\ell)=\Phi_\ell$ and put $W:=zs/\bigl((1-us)(1-vs)\bigr)$. Substituting
\eqref{kc:eq:Phi} and exchanging the order of summation,
\[
  \sum_{\ell\ge1}\frac{z^\ell}{\ell}v(\ell,x)\Phi_\ell
  =\sum_Ly_L\,[s^L]\sum_{\ell\ge1}\frac1\ell\Bigl[\bigl((x-1)W\bigr)^\ell-(xW)^\ell\Bigr]
  =\sum_Ly_L\,[s^L]\log\frac{1-xW}{1-(x-1)W},
\]
and $1-xW=\bigl((1-us)(1-vs)-xzs\bigr)/\bigl((1-us)(1-vs)\bigr)$, so the logarithm is
exactly \eqref{kc:eq:GL} and the exponent equals $\sum_Ly_LG_L$. Extracting the
monomial $\prod_Ly_L^{m_L}$ from $\exp(\sum_Ly_LG_L)$ yields
$\prod_LG_L^{m_L}/m_L!$, and \eqref{kc:eq:qint} follows.

It remains to identify $G_L$. The two quadratics in $s$ factor as
$(1-As)(1-Bs)$ and $(1-Cs)(1-Ds)$ with $A+B=u+v+xz$, $AB=uv$ and
$C+D=u+v+(x-1)z$, $CD=uv$; since
$\log(1-As)(1-Bs)=-\sum_L(A^L+B^L)s^L/L$, the coefficient of $s^L$ in \eqref{kc:eq:GL}
is $\bigl((C^L+D^L)-(A^L+B^L)\bigr)/L$. Waring's formula
$A^L+B^L=\sum_j(-1)^j\frac{L}{L-j}\binom{L-j}{j}(A+B)^{L-2j}(AB)^j$ gives
\eqref{kc:eq:GLexp}.
\end{proof}

\subsection{The balanced extraction}

Two obstructions remain in \eqref{kc:eq:qint}: the extraction $[u^av^a]$, and the
integral over $x$. Both can be removed. The first only appears to be a
two-variable extraction.

\begin{lemma}\label{kc:lem:balanced}
Each $G_L$ depends on $u$ and $v$ only through $\varepsilon_1=u+v$ and
$\varepsilon_2=uv$, and
\[
  [u^av^a]\,\varepsilon_1^{\,p}\varepsilon_2^{\,J}=\binom{2(a-J)}{a-J}\cdot\bigl[\,p=2(a-J)\,\bigr].
\]
\end{lemma}

\begin{proof}
The two quadratics in Theorem~\ref{kc:thm:collapse} are
$T^2-(\varepsilon_1+xz)T+\varepsilon_2$ and $T^2-(\varepsilon_1+(x-1)z)T+\varepsilon_2$, so
$G_L$ is a polynomial in $\varepsilon_1,\varepsilon_2,z,x$ by \eqref{kc:eq:GLexp}. For the
second claim, $\varepsilon_1^p\varepsilon_2^J=(u+v)^p(uv)^J$ contributes monomials
$u^{J+i}v^{J+p-i}$; matching both exponents to $a$ forces $i=a-J$ and $p=2(a-J)$,
with coefficient $\binom{p}{a-J}$.
\end{proof}

Write $P_\pm:=\varepsilon_1+\xi_\pm z$, with $\xi_+=x$ and $\xi_-=x-1$. By
\eqref{kc:eq:GLexp}, a term of $\prod_iG_{\nu_i}$ indexed by $(j_1,\dots,j_r)$ carries
$\varepsilon_2^J$ with $J=\sum_ij_i$, together with $\prod_i\bigl[P_-^{e_i}-P_+^{e_i}\bigr]$
where $e_i=\nu_i-2j_i$; the latter is homogeneous of degree $|e|=N-2J$ in
$(\varepsilon_1,z)$. By Lemma~\ref{kc:lem:balanced} only the part of $\varepsilon_1$-degree
$2(a-J)$ survives, and since $|e|-m=N-2J-m=2(a-J)$ this is exactly the part of
$z$-degree $m$. Setting $\varepsilon_1=1$, by homogeneity, everything reduces to a
single quantity, which we now evaluate.

\begin{lemma}\label{kc:lem:Tm}
Let $e_1,\dots,e_r\ge1$ be integers, $|e|=\sum_ie_i$, and let $\cD_D(e)$ be as in
\eqref{kc:eq:DD}; one also has
$\cD_D(e)=\sum_{S\subseteq[r]}(-1)^{|S|}\binom{|e|-\sum_{i\in S}e_i}{D}$. Put
\[
  \cT_m(e):=\int_0^1[z^m]\prod_{i=1}^{r}\Bigl[\bigl(1+(x-1)z\bigr)^{e_i}-\bigl(1+xz\bigr)^{e_i}\Bigr]dx .
\]
Then $\cT_m(e)$ is given by \eqref{kc:eq:Tm}, and if $|e|>m$ it is given by the two
terms \eqref{kc:eq:Tm2}. In every case $\cT_m(e)=0$ unless $m\equiv r\pmod 2$.
\end{lemma}

\begin{proof}
Substitute $\beta=1+xz$, so that $1+(x-1)z=\beta-z$ and $d\beta=z\,dx$, giving
\[
  \cT_m(e)=[z^m]\frac1z\int_1^{1+z}\prod_i\bigl[(\beta-z)^{e_i}-\beta^{e_i}\bigr]d\beta .
\]
Expanding $(\beta-z)^e-\beta^e=\sum_{d\ge1}\binom ed(-z)^d\beta^{e-d}$ and multiplying
out,
\[
  \prod_i\bigl[(\beta-z)^{e_i}-\beta^{e_i}\bigr]=\sum_{D\ge r}(-z)^D\beta^{|e|-D}\cD_D(e),
\]
while $\int_1^{1+z}\beta^{|e|-D}d\beta=\bigl((1+z)^{|e|-D+1}-1\bigr)/(|e|-D+1)$.
Extracting $[z^{m+1-D}]$ from the bracket gives $\binom{|e|-D+1}{m+1-D}$ for
$D\le m$, and $0$ for $D=m+1$ since the bracket has no constant term. Using
$\frac{1}{M+1}\binom{M+1}{j}=\frac1j\binom{M}{j-1}$ with $M=|e|-D$ and $j=m+1-D$
gives \eqref{kc:eq:Tm}.

Suppose now $|e|>m$. Both sides of
$\frac{1}{m+1-D}\binom{|e|-D}{m-D}=\frac{1}{|e|-m}\binom{|e|-D}{m+1-D}$ equal
$\frac{(|e|-D)!}{(m+1-D)!\,(|e|-m)!}$, so it suffices to evaluate
$\sum_D(-1)^D\binom{|e|-D}{m+1-D}\cD_D(e)$. Writing
$\binom{|e|-D}{m+1-D}=[t^{m+1-D}](1+t)^{|e|-D}$ and summing over all $D\ge0$,
\[
  \sum_{D\ge0}(-1)^D\binom{|e|-D}{m+1-D}\cD_D(e)=[t^{m+1}]\,(1+t)^{|e|}\,
  \Pi\Bigl(\frac{-t}{1+t}\Bigr),\qquad \Pi(w):=\prod_i\bigl((1+w)^{e_i}-1\bigr).
\]
At $w=-t/(1+t)$ one has $1+w=(1+t)^{-1}$, whence
$(1+t)^{|e|}\Pi(-t/(1+t))=\prod_i\bigl[1-(1+t)^{e_i}\bigr]=(-1)^r\Pi(t)$, and the full
sum is $(-1)^r\cD_{m+1}(e)$. The sum in \eqref{kc:eq:Tm} omits exactly the term
$D=m+1$, which contributes $(-1)^{m+1}\binom{|e|-m-1}{0}\cD_{m+1}(e)$; subtracting
it leaves $\bigl[(-1)^r+(-1)^m\bigr]\cD_{m+1}(e)$, and dividing by $|e|-m$ gives
\eqref{kc:eq:Tm2}.

Finally, for $|e|>m$ the vanishing is the factor $(-1)^r+(-1)^m$. For $|e|=m$ the
same substitution gives $\cT_m(e)=\int_0^1\prod_i\bigl((x-1)^{e_i}-x^{e_i}\bigr)dx$,
and $x\mapsto1-x$ sends $(x-1)^e-x^e$ to $(-1)^{e+1}\bigl[(x-1)^e-x^e\bigr]$, so this
integral equals $(-1)^{m+r}$ times itself. The alternative expression for $\cD_D$
follows from $\prod_i((1+w)^{e_i}-1)=\sum_S(-1)^{|S|}(1+w)^{|e|-\sum_{i\in S}e_i}$.
\end{proof}

\begin{proof}[Proof of Theorem~\ref{kc:thm:main}]
Substitute the expansion \eqref{kc:eq:GLexp} of each $G_{\nu_i}$ into \eqref{kc:eq:qint}.
By Lemma~\ref{kc:lem:balanced} the $\varepsilon_1$-degree is forced to be $2(a-J)$,
contributing $\binom{2(a-J)}{a-J}$, and all terms with $J>a$ vanish. Setting
$\varepsilon_1=1$ by homogeneity, what remains of the integral over $x$ and of the
extraction $[z^m]$ is precisely $\cT_m(e)$, which Lemma~\ref{kc:lem:Tm} evaluates.
\end{proof}

\begin{corollary}\label{kc:cor:sign}
$q_{k,m}(\nu)=0$ unless $m\equiv\ell(\nu)\pmod2$.
\end{corollary}

\begin{proof}
Every term of \eqref{kc:eq:main} carries the factor $\cT_m(e)$, which vanishes unless
$m\equiv r=\ell(\nu)$ by Lemma~\ref{kc:lem:Tm}.
\end{proof}

This is the sign obstruction $\eps(\pi|_U)=+1$; note that
$N-\ell(\nu)\equiv m-\ell(\nu)\pmod2$.

\subsection{Consequences}\label{kc:sec:consequences}

\begin{corollary}\label{kc:cor:complexity}
Set $\Omega_L(\zeta,\omega):=\bigl(p_L(1+\omega,\zeta)-p_L(1,\zeta)\bigr)/L$, where
$p_L(y,\zeta)$ denotes the Waring power sum, so that
$[\zeta^j\omega^d]\Omega_L=\frac{(-1)^j}{L-j}\binom{L-j}{j}\binom{L-2j}{d}$ for $d\ge1$.
Then
\begin{equation}\label{kc:eq:fast}
  q_{k,m}(\nu)=\frac{(-1)^mm}{\binom{a+m-1}{m-1}^2\prod_Lm_L!}
  \sum_{J=0}^{a}\!\sum_{D=r}^{m}\frac{(-1)^D}{m+1-D}\binom{2(a-J)}{a-J}
  \binom{N-2J-D}{m-D}\,[\zeta^J\omega^D]\prod_{i=1}^{r}\Omega_{\nu_i}(\zeta,\omega),
\end{equation}
and $q_{k,m}(\nu)$ may be evaluated in $O(k^5)$ arithmetic operations on rationals of
bit size $O(k\log k)$, independently of $n$.
\end{corollary}

\begin{proof}
Formula \eqref{kc:eq:fast} is \eqref{kc:eq:main} with the sums over $j$ and over $d$
packaged: by \eqref{kc:eq:DD}, $[\zeta^J\omega^D]\prod_i\Omega_{\nu_i}$ is exactly
$\sum(-1)^J\prod_i\frac{1}{\nu_i-j_i}\binom{\nu_i-j_i}{j_i}\binom{e_i}{d_i}$ over
$\sum j_i=J$ and $\sum d_i=D$. Truncating at $\zeta$-degree $a$ and $\omega$-degree
$m+1$ leaves $O(am)$ monomials; forming the product requires $r\le m$
multiplications, each costing $O((am)^2)$, so $O(a^2m^3)=O(k^5)$ in all, and the
final double sum has $O(am)$ terms. The coefficients are bounded by the entries of
the Waring expansion, of bit size $O(k\log k)$.
\end{proof}

\begin{corollary}\label{kc:cor:zagier}
For every $k\ge m\ge1$ and every $r$, the quantity
$\sum_{\nu\vdash N,\ \ell(\nu)=r}q_{k,m}(\nu)$ equals the probability that a product of
two random full $m$-cycles has exactly $r$ cycles, and in particular does not
depend on $k$.
\end{corollary}

\begin{proof}
Immediate from $\#\cyc(\pi|_U)=\#\cyc(\eta)$, Lemma~\ref{kc:lem:gluing}(iii).
Alternatively, setting $y_L=y$ for all $L$ in the proof of
Theorem~\ref{kc:thm:collapse} gives $\Phi_\ell=y\bigl((1-u)(1-v)\bigr)^{-\ell}$, and
$[u^a](1-u)^{-m}=\binom{a+m-1}{m-1}$ cancels the prefactor, leaving an expression
free of $a$.
\end{proof}

The resulting law is Zagier's \cite{Zag95}.

\begin{corollary}\label{kc:cor:onecycle}
For $m\ge1$, $q_{k,m}\bigl((2k-m)\bigr)=2/(m+1)$ if $m$ is odd, and $0$ if $m$ is
even.
\end{corollary}

\begin{proof}
Here $r=1$, so $\cD_D(e)=\binom eD$ and \eqref{kc:eq:main} is a single sum over $j$; for
$m$ even it vanishes by Corollary~\ref{kc:cor:sign}. For $m$ odd, the type
$\nu=(N)$ forces $\eta$ to be an $m$-cycle, and $F_{(m)}/((m-1)!)^2=2/(m+1)$ by
\eqref{kc:eq:boccara}.
\end{proof}

\begin{corollary}\label{kc:cor:twoparts}
Let $\nu=(\nu_1,\nu_2)$. For $m$ odd, $q_{k,m}(\nu)=0$. For $m$ even,
$\cD_{m+1}(e_1,e_2)=\binom{e_1+e_2}{m+1}-\binom{e_1}{m+1}-\binom{e_2}{m+1}$, so that
\[
  q_{k,m}(\nu_1,\nu_2)=\frac{m}{\binom{a+m-1}{m-1}^2\prod_Lm_L!}\,
  \bigl(S+B\bigr),
\]
where
\[
  S=\sum_{\substack{j_1,j_2\ge0\\ J<a}}\frac{(-1)^J}{a-J}\binom{2(a-J)}{a-J}
  \frac{\binom{\nu_1-j_1}{j_1}\binom{\nu_2-j_2}{j_2}}{(\nu_1-j_1)(\nu_2-j_2)}
  \biggl[\binom{N-2J}{m+1}-\binom{e_1}{m+1}-\binom{e_2}{m+1}\biggr]
\]
and $B$ denotes the contribution of the terms with $J=a$ in \eqref{kc:eq:main},
divided by the prefactor there.
\end{corollary}

\begin{proof}
The stated evaluation of $\cD_{m+1}$ is Vandermonde's identity with the two terms
$d_1=0$ and $d_2=0$ removed. The rest is \eqref{kc:eq:Tm2} together with
$|e|-m=2(a-J)$.
\end{proof}

\begin{corollary}\label{kc:cor:families}
\begin{enumerate}
\item[(i)] Let $\nu=(L,1^{m-1})$ with $L=2(k-m)+1$. The parts equal to $1$ force
$j_i=0$ and $d_i=1$, so $\cD_{m+1}(e)=\binom{L-2j}{2}$ and \eqref{kc:eq:main} becomes the
single sum
\[
  q_{k,m}\bigl((L,1^{m-1})\bigr)=\frac{m}{\binom{a+m-1}{m-1}^2(m-1)!}
  \Biggl\{\sum_{j=0}^{a-1}\frac{(-1)^j}{a-j}\binom{2(a-j)}{a-j}
  \frac{\binom{L-j}{j}}{L-j}\binom{L-2j}{2}+B\Biggr\},
\]
with $B$ as in Corollary~\ref{kc:cor:twoparts}.
\item[(ii)] Let $\nu=(2^r)$ with $r=k-m/2$, so that $m$ is even, and suppose that
$a\ge1$. Only $j=0$ contributes, and
\[
  q_{k,m}\bigl((2^r)\bigr)=\frac{m\binom{2a}{a}\binom{r}{m+1-r}\,2^{\,r-m-1}}
  {a\binom{a+m-1}{m-1}^2\,r!}
\]
when $m\equiv r\pmod 2$, and $q_{k,m}\bigl((2^r)\bigr)=0$ otherwise. For instance
$q_{6,4}\bigl((2,2,2,2)\bigr)=1/100$ and $q_{9,6}\bigl((2^6)\bigr)=1/18816$.
\end{enumerate}
\end{corollary}

\begin{proof}
(i) A part $\nu_i=1$ admits only $j_i=0$, whence $e_i=1$ and $\binom{e_i}{d_i}=0$
unless $d_i=1$; so in $\cD_{m+1}(e)$ the $m-1$ unit parts absorb $m-1$ of the
$m+1$ units and the large part takes $d=2$.

(ii) A part $\nu_i=2$ admits $j_i\in\{0,1\}$, and $j_i=1$ gives $e_i=0$, which
annihilates $\cD_D(e)$; so $J=0$ and $a-J=a$. Each $e_i=2$, so a composition of
$m+1$ into $r$ parts $d_i\in\{1,2\}$ is determined by which $m+1-r$ parts equal
$2$, and contributes $2^{r-(m+1-r)}$; hence
$\cD_{m+1}=\binom{r}{m+1-r}2^{2r-m-1}$. Finally
$\prod_i\frac{1}{\nu_i-j_i}\binom{\nu_i-j_i}{j_i}=2^{-r}$ and $\prod_Lm_L!=r!$, and
\eqref{kc:eq:Tm2} contributes $2(-1)^m/(2a)$.
\end{proof}

\begin{remark}\label{kc:rem:irregular}
The values $q_{k,m}(\nu)$ for $\nu$ with two parts are irregular: at $m=4$ they are
$\frac6{25},\frac{27}{100},\frac{17}{75},\frac{29}{300}$ for $k=6$ and
$\frac6{49},\frac{25}{147},\frac{214}{1225},\frac{586}{3675},\frac{74}{525},\frac{23}{350}$
for $k=8$, with denominators governed by $3\binom{a+m-1}{m-1}^2$. The residual
structure in \eqref{kc:eq:main} is one summation index per part of $\nu$, arising from
the Waring expansion. For $m\equiv\ell(\nu)$ the portion of \eqref{kc:eq:fast} with
$J<a$ may be written as the single coefficient
$[t^a\omega^{m+1}]\,2\log\frac{2}{1+\sqrt{1-4t}}\prod_i\Omega_{\nu_i}(t,\omega)$, since
$\sum_{g\ge1}\binom{2g}{g}t^g/g=2\log\frac{2}{1+\sqrt{1-4t}}$; the weight series here is
algebraic rather than rational, and the sum over $J$ does not telescope in the way
the sum over $D$ did in Lemma~\ref{kc:lem:Tm}.
\end{remark}

\begin{question}\label{kc:q:bounded}
Is there a formula for $q_{k,m}(\nu)$, valid for all $\nu$, with a bounded number of
summation indices? Corollary~\ref{kc:cor:families} provides two infinite families for
which the answer is affirmative.
\end{question}

\section{The cycle type of \texorpdfstring{$\pi$}{pi}}\label{kc:sec:type}

\begin{proof}[Proof of Theorem~\ref{kc:thm:local}]
Condition on $(A,B)$. By Lemma~\ref{kc:lem:support}(i) every point of $O$ is fixed by
$\pi$, so $\type(\pi)=\type(\pi|_U)\cup1^{n-N}$ with $N=2k-M$; hence
$\pi\in C_\rho$ if and only if $\pi|_U$ has type $\bar\rho\cup1^{N-d}$, which
requires $N\ge d$. By Lemma~\ref{kc:lem:support}(ii) the conditional probability of
this depends only on $M$ and equals $q_{k,M}\bigl(\bar\rho\cup1^{2k-M-d}\bigr)$.
Averaging over the law of $M$ gives the stated identity. Validity for all $n\ge k$,
rather than only $n\ge2k$, is automatic: if $m<2k-n$ then $k-m>n-k$ and
$\binom{n-k}{k-m}=0$, so the terms describing overlaps too small to fit inside
$[n]$ drop out.
\end{proof}

\begin{proof}[Proof of Theorem~\ref{kc:thm:poly}]
Substitute $\binom{n-k}{k-m}=(n-k)_{k-m}/(k-m)!$ and $\binom nk=(n)_k/k!$ into
Theorem~\ref{kc:thm:local}. Each $(n-k)_{k-m}$ is a polynomial in $n$ of degree
$k-m\le k$; the constants $q_{k,m}$ do not involve $n$ by
Definition~\ref{kc:def:q}; and the number of summands is $k+1$ for every $n$.
\end{proof}

The degree bound is attained: the term $m=0$ contributes $k!\,(n-k)_k$, of degree
exactly $k$, whenever $q_{k,0}$ is nonzero, that is for $\bar\rho=(k,k)$.

\begin{example}\label{kc:ex:k34}
For $k=3$ the reduced types of positive probability are
$(\,)$, $(3)$, $(2,2)$, $(5)$, $(3,3)$, with probabilities
\[
  \frac{3}{(n)_3},\quad\frac{3(3n-8)}{(n)_3},\quad\frac{9(n-3)}{(n)_3},\quad
  \frac{9(n-4)(n-3)}{(n)_3},\quad\frac{(n-5)(n-4)(n-3)}{(n)_3},
\]
which sum to $1$ identically in $n$. For $k=4$ the reduced types of positive
probability are $(\,)$, $(3)$, $(2,2)$, $(5)$, $(4,2)$, $(3,3)$, $(7)$, $(4,4)$, with
probabilities $1/(n)_4$ times
\begin{gather*}
  4,\quad16(n-3),\quad4(8n-31),\quad16(n-4)(n-2),\\
  32(n-5)(n-4),\quad24(n-5)(n-4),\quad16(n-4)_3,\quad(n-4)_4 .
\end{gather*}
\end{example}

It is worth isolating where the modular structure of the problem resides, since it
is genuinely present and yet invisible in Theorem~\ref{kc:thm:poly}. By
Lemma~\ref{lem:reflect}, $\gamma(\mu)$ vanishes unless $m-\ell(\mu)$ is even;
Corollary~\ref{kc:cor:onecycle} vanishes for even $m$; and Corollary~\ref{kc:cor:sign}
is a parity statement. All of this is parity in the overlap $M$, not in $n$.

\begin{proposition}\label{kc:prop:modular}
For fixed $k$, all modular dependence in the law of $\pi$ is a parity phenomenon in
$M$:
\begin{enumerate}
\item[(i)] the constants $q_{k,m}$ carry all of it and do not involve $n$;
\item[(ii)] the only parity constraint on the outcome is $\eps(\pi)=+1$, that is,
$d-\ell(\bar\rho)$ even, a condition on $\bar\rho$ alone;
\item[(iii)] the $n$-dependence enters only through the hypergeometric mixture over
$m$, which is a ratio of products of linear factors in $n$.
\end{enumerate}
\end{proposition}

\begin{proof}
(i) is Definition~\ref{kc:def:q}. For (ii), $\eps(\pi)=((-1)^{k-1})^2=+1$ for all $k$
and $n$, while $\eps(\rho)=(-1)^{n-\ell(\rho)}$ with $\ell(\rho)=\ell(\bar\rho)+(n-d)$,
so $n-\ell(\rho)=d-\ell(\bar\rho)$, which does not involve $n$. Part (iii) is
Theorem~\ref{kc:thm:poly}.
\end{proof}

When $k=n$ the reduction degenerates: $A=B=[n]$ forces $M=n$, the mixture
collapses to the single term $m=n$, and $\PP[\pi\in C_\rho]=q_{n,n}(\rho)$. Parity in
$M$ then \emph{is} parity in $n$. This is the whole of the difference between the
two regimes, and \S\ref{kc:sec:threshold} makes it quantitative.

\section{Marked points}\label{kc:sec:marked}

\subsection{Conjugation invariance}

\begin{lemma}\label{kc:lem:conj}
Let $\cC\subseteq\Sym_n$ be closed under conjugation and let $\sigma,\tau$ be
independent and uniform on $\cC$. Then $g\pi g^{-1}$ has the same law as
$\pi=\sigma\tau$ for every $g\in\Sym_n$. Consequently $\PP[\pi=\rho]$ depends on $\rho$
only through $\type(\rho)$, and conditionally on $\type(\pi)=\lambda$ the permutation
$\pi$ is uniform on $C_\lambda$.
\end{lemma}

\begin{proof}
We have $g\pi g^{-1}=(g\sigma g^{-1})(g\tau g^{-1})$, and $x\mapsto gxg^{-1}$ is a
bijection of $\cC$ onto itself, hence preserves the uniform measure; it acts on
independent coordinates, so $(g\sigma g^{-1},g\tau g^{-1})$ has the same law as
$(\sigma,\tau)$. If $\type(\rho)=\type(\rho')$ then $\rho'=g\rho g^{-1}$ for some $g$,
whence $\PP[\pi=\rho']=\PP[\pi=\rho]$; the conditional law is therefore constant on
$C_\lambda$.
\end{proof}

Thus the whole law of $\pi$ is encoded in its cycle-type distribution, and every
question about specific labelled points reduces to that distribution together with
a computation for uniform random set partitions.

\begin{lemma}\label{kc:lem:unif}
Let $\lambda\vdash n$ have parts $\lambda_1,\dots,\lambda_t\ge2$ together with $n-d$
parts equal to $1$, where $d=\sum_c\lambda_c$. Let $\varpi$ be uniform on $C_\lambda$
and let $\Pi=\{B_1,\dots,B_s\}$ be a set partition of $[K]$ with $|B_i|=b_i$. Then
\begin{equation}\label{kc:eq:Funif}
  F^{\mathrm{unif}}_{\bar\lambda}(\Pi):=\PP\bigl[\Pi\le\Rr(\varpi)\bigr]
  =\frac{1}{(n)_K}\sum_\psi\Bigl(\prod_{c=1}^{t}(\lambda_c)_{j_c(\psi)}\Bigr)(n-d)_{s_\ast(\psi)},
\end{equation}
where $\psi$ runs over the maps $\{1,\dots,s\}\to\{1,\dots,t\}\cup\{\ast\}$ which send
only singleton blocks to $\ast$, and where $j_c(\psi)=\sum_{\psi(i)=c}b_i$ and
$s_\ast(\psi)=|\psi^{-1}(\ast)|$. In particular the right-hand side depends on
$\lambda$ only through $\bar\lambda$ and $n$, and $(n)_KF^{\mathrm{unif}}_{\bar\lambda}(\Pi)$
is a polynomial in $n$ of degree at most $K$.
\end{lemma}

\begin{proof}
Realise $\varpi$ as follows: fix a set $V=\bigsqcup_cV_c$ with $|V_c|=\lambda_c$, let
$f:[n]\to V$ be a uniform bijection, and give each $f^{-1}(V_c)$ a uniform cyclic
order. Every set partition of $[n]$ with block sizes $\lambda$ arises from the same
number of maps $f$, and every $\varpi\in C_\lambda$ from the same number of pairs,
so this realises the uniform distribution on $C_\lambda$.

The event $\Pi\le\Rr(\varpi)$ says that each $f(B_i)$ lies in a single $V_c$; on this
event the map $\psi$ recording the index is well defined, and the events indexed by
distinct $\psi$ are disjoint. As $f|_{[K]}$ is a uniform injection into $V$, we have
$\PP\bigl[f(B_i)\subseteq V_{\psi(i)}\ \forall i\bigr]=\prod_c(\lambda_c)_{j_c}\big/(n)_K$.
Parts with $\lambda_c=1$ admit only singleton blocks, and distinct singleton blocks
must use distinct such parts, which contributes $(n-d)_{s_\ast}$ upon summation. The
degree claim holds because $(n-d)_{s_\ast}$ is the only factor involving $n$ and the
index set of $\psi$ does not.
\end{proof}

\begin{proof}[Proof of Theorem~\ref{kc:thm:marked}]
By Lemma~\ref{kc:lem:conj}, conditionally on $\type(\pi)=\lambda$ the permutation $\pi$ is
uniform on $C_\lambda$, so that
$F(\Pi)=\sum_{\lambda\vdash n}\PP[\type(\pi)=\lambda]F^{\mathrm{unif}}_{\bar\lambda}(\Pi)$. By
Theorem~\ref{kc:thm:local} only $|\bar\lambda|\le2k$ contributes, and by
Lemma~\ref{kc:lem:unif} the second factor depends on $\lambda$ only through $\bar\lambda$;
grouping by $\bar\rho=\bar\lambda$ gives the displayed formula. For the degree, multiply
Theorem~\ref{kc:thm:poly}, of degree at most $k$ over $(n)_k$, by Lemma~\ref{kc:lem:unif},
of degree at most $K$ over $(n)_K$, and sum a number of terms not depending on $n$.
For $G(\Pi)$, note that $\Pi\le\Rr(\pi)$ holds if and only if $\Rr(\pi)$ is one of the
finitely many coarsenings of $\Pi$, and that these events are disjoint; so
$F(\Pi)=\sum_{\Lambda\ge\Pi}G(\Lambda)$, and M\"obius inversion over the partition
lattice gives $G(\Pi)=\sum_{\Lambda\ge\Pi}\mu(\Pi,\Lambda)F(\Lambda)$ with integer
coefficients not depending on $n$. Finally $n\ge K$ is needed for the marked points
to exist and $n\ge k$ for $\cC_k$ to be nonempty; if $|\bar\rho|>n$ then the
corresponding probability vanishes, as does the polynomial of
Theorem~\ref{kc:thm:poly}, since $q_{k,m}(\bar\rho\cup1^{2k-m-d})=0$ once $2k-m<d$ and
$\binom{n-k}{k-m}=0$ once $m<2k-n$.
\end{proof}

\begin{example}\label{kc:ex:F}
For $k=3$,
\[
  F\bigl(\{\{1,2\}\}\bigr)=\frac{6\,(2n^3+6n^2-101n+198)}{n^2(n-1)^2(n-2)},\qquad
  F\bigl(\{\{1,2,3\}\}\bigr)=\frac{6\,(2n^3+66n^2-527n+936)}{n^2(n-1)^2(n-2)^2},
\]
and for $k=4$,
\begin{align*}
  F\bigl(\{\{1,2\}\}\bigr)&=\frac{8\,(3n^4+18n^3-591n^2+3262n-5498)}{n^2(n-1)^2(n-2)(n-3)},\\
  F\bigl(\{\{1,2,3\}\}\bigr)&=\frac{48\,(n^4+48n^3-829n^2+4226n-6966)}{n^2(n-1)^2(n-2)^2(n-3)}.
\end{align*}
In each case the denominator divides $(n)_k(n)_K$, as Theorem~\ref{kc:thm:marked}
predicts.
\end{example}

\subsection{The local description}

The localisation of \S\ref{kc:sec:local} gives a second description of $F(\Pi)$, which
does not pass through the cycle-type law and which we use in \S\ref{kc:sec:twopoint}.
Call a map $\varphi:[K]\to\{I,A',B',O\}$ a \emph{cell placement}, write
$L_\bullet=\varphi^{-1}(\bullet)$ and $V=L_I\cup L_{A'}\cup L_{B'}$, and let
$r_{k,m}(\varphi,\Pi)$ denote the conditional probability of $\{\Pi\le\Rr(\pi)\}$
given $M=m$ and given that the marked points occupy cells according to $\varphi$; by
Lemma~\ref{kc:lem:support}(ii) and exchangeability within cells this does not depend
on $n$.

\begin{proposition}\label{kc:prop:localF}
One has $r_{k,m}(\varphi,\Pi)=0$ if some block of $\Pi$ of size at least $2$ meets
$L_O$, and also if $|L_I|>m$. Otherwise:
\begin{enumerate}
\item[(i)] if $m=0$ then $r_{k,0}(\varphi,\Pi)=1$ when no block of $\Pi$ meets both
$L_{A'}$ and $L_{B'}$, and $0$ otherwise;
\item[(ii)] if $m\ge1$, fix distinct points $\iota(i)\in I$ for $i\in L_I$; then
\[
  r_{k,m}(\varphi,\Pi)=\sum_{h_A:L_{A'}\to I}\ \sum_{h_B:L_{B'}\to I}
  \frac{(m-1)!\prod_c|h_A^{-1}(c)|!}{(|L_{A'}|+m-1)!}\cdot
  \frac{(m-1)!\prod_c|h_B^{-1}(c)|!}{(|L_{B'}|+m-1)!}\cdot
  F_m\bigl(\Lambda(h_A,h_B)\bigr),
\]
where $\Psi:V\to I$ is $\iota$ on $L_I$, $h_A$ on $L_{A'}$ and $h_B$ on $L_{B'}$;
where $\Lambda(h_A,h_B)$ is the partition of $\Psi(V)$ induced by the blocks of the
join $\Pi|_V\vee\ker\Psi$; and where $F_m(\Lambda)$ is the probability that every
block of $\Lambda$ lies in a single cycle of a product of two independent uniform
full $m$-cycles.
\end{enumerate}
Consequently, for $n\ge\max(k,K)$,
\begin{equation}\label{kc:eq:localF}
  F(\Pi)=\sum_{m=0}^{k}\frac{\binom km\binom{n-k}{k-m}}{\binom nk}\,\frac{1}{(n)_K}
  \sum_\varphi(m)_{|L_I|}(k-m)_{|L_{A'}|}(k-m)_{|L_{B'}|}(n-2k+m)_{|L_O|}\,r_{k,m}(\varphi,\Pi).
\end{equation}
\end{proposition}

\begin{proof}
Points of $O$ are fixed by $\pi$, hence lie alone in their cycle, which gives the
first assertion; and the marked points of $L_I$ occupy distinct points of $I$, which
is impossible if $|L_I|>m$. For (i), when $m=0$ the permutation $\pi$ has exactly two
nontrivial cycles, with supports $A'$ and $B'$.

For (ii), condition further on $\eta$, $g_\sigma$ and $g_\tau$. By
Proposition~\ref{kc:prop:indep}, $\Pi\le\Rr(\pi)$ holds if and only if $\Phi$ is constant
on each block of $\Pi|_V$, that is, if and only if each set $\Psi(W)$, for $W$ a block
of $\Pi|_V$, lies in a single $\eta$-orbit. As the orbits partition $I$, this is
equivalent to $\Lambda(h_A,h_B)\le\Rr(\eta)$. Now $\eta$ is a product of two
independent uniform full $m$-cycles and is independent of $(g_\sigma,g_\tau)$, whose
restrictions to the marked points have the law \eqref{kc:eq:insertion}; and the law of
$\eta$ is invariant under relabelling $I$, so that $\PP[\Lambda\le\Rr(\eta)]$
depends only on the block sizes of $\Lambda$.

For \eqref{kc:eq:localF}, note that given $M=m$ the ordered partition $(I,A',B',O)$ is
uniform among ordered partitions of $[n]$ with sizes $(m,k-m,k-m,n-2k+m)$, since
$(A,B)$ is uniform among pairs of $k$-sets with overlap $m$. Realising it by a uniform
bijection as in Lemma~\ref{kc:lem:unif}, the restriction to $[K]$ is a uniform
injection, so the probability that the marked points occupy cells according to
$\varphi$ is the displayed product of falling factorials divided by $(n)_K$. Multiply
by $r_{k,m}(\varphi,\Pi)$, sum over $\varphi$, and average over $M$.
\end{proof}

For two full cycles the containment probability is a sum of the strong
separation probabilities of Part~1. If $\Lambda$ has blocks
$\Lambda_1,\dots,\Lambda_s$, then sorting the pairs of full cycles according to
which blocks share a cycle gives
\[
  F_m(\Lambda)=\sum_{Q}f_{\alpha_Q}(m),
\]
where $Q$ runs over the set partitions of $\{1,\dots,s\}$ and $\alpha_Q$ is the
composition formed by the sizes $\sum_{i\in G}|\Lambda_i|$, $G\in Q$; here we use
that the law of a product of two uniform full cycles is invariant under
relabelling. Each term is given in closed form by Theorem~\ref{thm:main}. The case
of two marked points, which is all we shall need, is \eqref{kc:eq:P2}.

\subsection{Recovering the cycle type from marked points}

The two halves of the problem determine each other. That $F$ and $G$ follow from
the cycle-type law is Theorem~\ref{kc:thm:marked}. The converse is less immediate,
since $K$ is fixed while a cycle type involves all $n$ points; nevertheless:

\begin{proposition}\label{kc:prop:recover}
For a tuple $b=(b_1,\dots,b_s)$ of integers at least $2$ with $K=\sum_jb_j$, let
$\Pi_b$ be any set partition of $[K]$ with block sizes $b$, and put
\[
  T_b:=(n)_K\,G(\Pi_b)=\E\Bigl[\sum_{(i_1,\dots,i_s)}\prod_{j=1}^{s}(c_{i_j})_{b_j}\Bigr],
\]
the inner sum being over ordered tuples of distinct cycles of $\pi$, of lengths
$c_{i_j}$. Then the family $\{T_b\}$ with $s\le k$ and $K\le2k$ determines
$\PP[\pi\text{ has reduced type }\bar\rho]$ for every $\bar\rho$.
\end{proposition}

\begin{proof}
For the displayed identity, condition on $\type(\pi)=\lambda$; the event
$\Rr(\pi)=\Pi_b$ requires each block to lie in a cycle and distinct blocks to lie in
distinct cycles. Realising $\pi$ as in Lemma~\ref{kc:lem:unif}, the number of injective
placements of $[K]$ realising a given assignment of the $s$ blocks to distinct
cycles $i_1,\dots,i_s$ is $\prod_j(\lambda_{i_j})_{b_j}$. Since every $b_j\ge2$, only
cycles of length at least $2$ contribute.

Let $m_j$ be the number of cycles of $\pi$ of length $j$, for $2\le j\le2k$; by
Theorem~\ref{kc:thm:local} no longer cycles occur, and $\sum_jm_j\le k$ since each such
cycle has length at least $2$ and they occupy at most $2k$ points. The reduced type
$\bar\rho$ is the vector $(m_2,\dots,m_{2k})$, and the $T_b$ are the joint factorial
moments of this point process on a finite set carrying at most $k$ points; such
moments of all orders at most $k$ determine its law. Concretely,
$T_b=\sum_{\bar\rho}\PP[\bar\rho]\,T_b(\bar\rho)$ is a linear system whose coefficient
matrix, together with the normalisation $\sum\PP=1$, has full column rank.
\end{proof}

\section{Two marked points}\label{kc:sec:twopoint}

The localisation gives Theorem~\ref{kc:thm:twopoint} directly; the only input
from Part~1 is \eqref{kc:eq:P2}.

\begin{proof}[Proof of Theorem~\ref{kc:thm:twopoint}]
By Lemma~\ref{kc:lem:conj}, conditionally on the cycle type of $\pi$ the pair $(1,2)$ is
a uniform ordered pair of distinct points, so with $c_1,c_2,\dots$ the cycle lengths
of $\pi$,
\[
  g_k(n)=\frac{\E\bigl[\sum_ic_i(c_i-1)\bigr]}{n(n-1)}=\frac{\E\bigl[\sum_ic_i^2\bigr]-n}{n(n-1)} .
\]
By Lemma~\ref{kc:lem:support}(i) the cycles of $\pi$ are the $n-N$ singletons of $O$
together with the cycles of $\pi|_U$, and
$\sum_{c\in\cyc(\pi|_U)}|c|^2=N+\#\{(p,q)\in U^2:p\neq q\text{ co-cyclic}\}$, so that
$g_k(n)=\E\bigl[\#\{p\neq q\text{ co-cyclic}\}\bigr]/(n(n-1))$. Conditioning on $M=m$
gives the stated formula with
$\Xi(k,m)=\sum_{p\neq q\in U}\PP[p,q\text{ co-cyclic}\mid M=m]$.

For $m=0$ the two nontrivial cycles are $A'$ and $B'$, each of size $k$, giving
$2k(k-1)$ ordered pairs. Let $m\ge1$ and write $P=P_2(m)$. By
Proposition~\ref{kc:prop:indep}, $p$ and $q$ are co-cyclic if and only if $\Psi(p)$ and
$\Psi(q)$ lie in the same $\eta$-orbit, where $\Psi$ is the identity on $I$,
$g_\sigma$ on $A'$ and $g_\tau$ on $B'$; moreover $\eta$ is independent of
$(g_\sigma,g_\tau)$, and two distinct points of $I$ are co-orbital with probability
$P=P_2(m)$ by \eqref{kc:eq:P2}. By Lemma~\ref{kc:lem:insertion},
$\PP[g_\sigma(y)=c]=1/m$ for a single point, while for two distinct points of $A'$,
\[
  \PP\bigl[g_\sigma(y)=g_\sigma(y')\bigr]=\sum_{c\in I}\frac{(m-1)!\,2!}{(m+1)!}=\frac{2}{m+1}.
\]
We may now count ordered pairs by cells. The pairs in $I\times I$ number $m(m-1)$
and are co-cyclic with probability $P$. The pairs within $A'$ or within $B'$ number
$2a(a-1)$, and for these the two images coincide with probability $2/(m+1)$ and are
otherwise distinct points of $I$, giving
$\frac{2}{m+1}+\bigl(1-\frac{2}{m+1}\bigr)P=\frac{2+(m-1)P}{m+1}$. The four mixed
cases involving $I$ contribute $4ma$ pairs and the two cases $A'\times B'$,
$B'\times A'$ contribute $2a^2$ pairs; in all of these the two images coincide with
probability $1/m$ and are otherwise distinct, giving
$\frac1m+\bigl(1-\frac1m\bigr)P=\frac{1+(m-1)P}{m}$. Since
$4ma+2a^2=2a(2m+a)=2a(m+k)$, summing gives the stated expression for $\Xi(k,m)$.
\end{proof}

\begin{example}\label{kc:ex:gk}
\begin{align*}
  g_2(n)&=\frac{4(n-2)(n+3)}{n^2(n-1)^2},\qquad
  g_3(n)=\frac{6\,(2n^3+6n^2-101n+198)}{n^2(n-1)^2(n-2)},\\
  g_4(n)&=\frac{8\,(3n^4+18n^3-591n^2+3262n-5498)}{n^2(n-1)^2(n-2)(n-3)},\\
  g_5(n)&=\frac{10\,(4n^5+40n^4-2160n^3+23080n^2-101899n+165115)}{n^2(n-1)^2(n-2)(n-3)(n-4)},\\
  g_6(n)&=\frac{12\,(5n^6+75n^5-6025n^4+105225n^3-862990n^2+3488982n-5602122)}{n^2(n-1)^2(n-2)(n-3)(n-4)(n-5)}.
\end{align*}
In each case $n^2g_k(n)\to2k(k-1)$ as $n\to\infty$, since only the term $m=0$
survives multiplication by $n^2$.
\end{example}

\section{The parity threshold}\label{kc:sec:threshold}

For fixed $k$ there is no residue-class dependence, by Theorem~\ref{kc:thm:poly}; for
$k=n$ there is. We now locate the transition. Everything is driven by a single
function.

\begin{definition}\label{kc:def:kappa}
The \emph{overlap kernel} is $\kappa(s):=\E\bigl[(-s)^M\bigr]$ for $s\in[0,1]$, where
$M=|A\cap B|$.
\end{definition}

\begin{proposition}\label{kc:prop:osc}
Write $P_2(m)=\frac12-\varepsilon(m)$, where
$\varepsilon(m)=\bigl(1+(-1)^m\bigr)/\bigl((m-1)(m+2)\bigr)$ for $m\ge2$, and for $1\le m\le k$ let
$C(k,m)$ denote the coefficient of $P$ in the expression for $\Xi(k,m)$ of
Theorem~\ref{kc:thm:twopoint}, so that
$C(k,m)=m(m-1)+\frac{2a(a-1)(m-1)}{m+1}+\frac{2a(m+k)(m-1)}{m}$. Then
\[
  g_k(n)=g_k^{\mathrm{sm}}(n)-\Osc_k(n),\qquad
  \Osc_k(n)=\frac{1}{n(n-1)}\,\E\Bigl[(-1)^M\frac{C(k,M)}{(M-1)(M+2)}\,\one_{\{M\ge2\}}\Bigr],
\]
where $g_k^{\mathrm{sm}}(n)$ is obtained from Theorem~\ref{kc:thm:twopoint} by replacing
$P_2(m)$, for $m\ge2$, with $\frac12-\bigl((m-1)(m+2)\bigr)^{-1}$. The term $\Osc_k(n)$ carries all
the residue-class dependence, and is an explicit finite combination of the values
$(s\,d/ds)^j\kappa(s)|_{s=1}$, of the integrals $\int_0^1s^j\kappa(s)\,ds$, and of the
two quantities $\PP[M=0]$ and $\PP[M=1]$.
\end{proposition}

\begin{proof}
The decomposition is the definition of $\varepsilon$: the quantity $P$ enters
$\Xi(k,m)$ only for $m\ge1$, and $C(k,1)=0$ since every term of $C$ carries a factor
$m-1$, so only the values $m\ge2$ contribute. For
the last assertion, write
$C(k,m)/\bigl((m-1)(m+2)\bigr)=\mathcal N(k,m)/\bigl(m(m+1)(m-1)(m+2)\bigr)$ with
$\mathcal N$ a polynomial in $m$ of bounded degree whose coefficients are polynomial
in $k$; partial fractions in $m$ express this as a polynomial in $m$ plus a bounded
combination of the functions $(m-c)^{-1}$ for $c\in\{0,-1,1,-2\}$. Now
$\E\bigl[(-1)^MM^j\one_{M\ge2}\bigr]$ is obtained from $(s\,d/ds)^j\kappa(s)|_{s=1}$
after subtracting the explicit terms $m=0,1$, and for $c<2$
\[
  \E\bigl[(-1)^M(M-c)^{-1}\one_{M\ge2}\bigr]
  =\int_0^1s^{-c-1}\bigl(\kappa(s)-\PP[M=0]+s\,\PP[M=1]\bigr)ds,
\]
the integrand being a power series with no negative powers after the subtraction.
\end{proof}

\begin{proof}[Proof of Theorem~\ref{kc:thm:kernel}]
For the generating function,
$\E[z^M]=[t^k](1+zt)^k(1+t)^{n-k}\big/\binom nk$, since the coefficient of $t^k$ in
$\sum_m\binom kmz^mt^m\sum_j\binom{n-k}{j}t^j$ is
$\sum_mz^m\binom km\binom{n-k}{k-m}$; put $z=-1$. For the first sum, $M$ is
hypergeometric with $\E\bigl[(M)_r\bigr]=\bigl((k)_r\bigr)^2/(n)_r$, so by the
binomial theorem $\E[(-1)^M]=\E[(1-2)^M]=\sum_r(-2)^r\E\bigl[\binom Mr\bigr]$ and
$\E\bigl[\binom Mr\bigr]=\bigl((k)_r\bigr)^2/(r!\,(n)_r)$. For the second, substitute
$t\mapsto1/t$: with $c=n-k$ one has $(1-t)^k(1+t)^c=(-1)^kt^nf(1/t)$ where
$f(w)=(1-w)^k(1+w)^c$, so that
$[t^k](1-t)^k(1+t)^c=(-1)^k[w^c](1-w)^k(1+w)^c$; expanding gives $(-1)^{k+c}$ times the
corresponding alternating expectation for a hypergeometric variable with
parameters $(n;c,c)$, and $k+c=n$.

For the limit, use the second form and write
$T_r=(-2)^r\bigl((c)_r\bigr)^2/(r!\,(n)_r)$. Since $c^2/n\to\lambda$, we have
$c\le\sqrt{(\lambda+1)n}\le n/2$ for $n$ large, so for $r\le c$ we get
$(n)_r\ge(n-c)^r\ge(n/2)^r$ and $\bigl((c)_r\bigr)^2\le c^{2r}$, whence
$|T_r|\le(4c^2/n)^r/r!\le(4\lambda+4)^r/r!$, which is summable and independent of
$n$. Pointwise, for fixed $r$,
\[
  \frac{\bigl((c)_r\bigr)^2}{(n)_r}=\frac{c^{2r}\prod_{i<r}(1-i/c)^2}{n^r\prod_{i<r}(1-i/n)}
  \longrightarrow\lambda^r,
\]
since $\lambda>0$ forces $c\to\infty$, while for $\lambda=0$ the ratio tends to $0$ for
$r\ge1$. Dominated convergence gives $\sum_rT_r\to\sum_r(-2\lambda)^r/r!=e^{-2\lambda}$.

At $n=2k$ we have $[t^k](1-t)^k(1+t)^k=[t^k](1-t^2)^k$, which is $0$ for $k$ odd and
$(-1)^{k/2}\binom{k}{k/2}$ for $k$ even; dividing by $\binom{2k}{k}$ and using
$\binom{k}{k/2}\sim2^k\sqrt{2/(\pi k)}$ and $\binom{2k}{k}\sim4^k/\sqrt{\pi k}$ gives
$|\kappa(1)|\sim\sqrt2\,2^{-k}$.
\end{proof}

The case $c=1$ can be made completely explicit, and shows that the split is
genuine as soon as $n-k$ is bounded.

\begin{theorem}\label{kc:thm:c1}
For $k=n-1$,
\[
  g_{n-1}(n)=\begin{cases}
  \dfrac{n^4-2n^3-2n^2-2n+8}{2n^3(n-2)},& n\text{ even},\\[10pt]
  \dfrac{n^4-n^3-4n+6}{2n^2(n-2)(n+1)},& n\text{ odd},
  \end{cases}
\]
two different rational functions, differing by $-2(n^3-2)\big/\bigl(n^3(n-2)(n+1)\bigr)$.
\end{theorem}

\begin{proof}
Two $(n-1)$-subsets of $[n]$ meet in $n-2$ or $n-1$ points, with
$\PP[M=n-1]=1/n$ and $\PP[M=n-2]=(n-1)/n$. Substituting into
Theorem~\ref{kc:thm:twopoint}, the term $m=n-1$ has $a=0$ and contributes
$(n-1)(n-2)P_2(n-1)$, while the term $m=n-2$ has $a=1$ and contributes
$(n-2)(n-3)P_2(n-2)+\frac{2(2n-3)}{n-2}\bigl(1+(n-3)P_2(n-2)\bigr)$. Exactly one of
$n-1$ and $n-2$ is even, determined by $n\bmod 2$; evaluating \eqref{kc:eq:P2} in the
two cases and simplifying gives the two expressions.
\end{proof}

The same argument gives a parity split for every $k=n-c$ with $c$ fixed: there $M$
ranges over the $c+1$ values $n-2c,\dots,n-c$, so that the parity of $M$ is a
deterministic function of $n\bmod2$ and a bounded shift.

\begin{question}\label{kc:q:osc}
Does $\Osc_k(n)$ obey the same threshold as $\kappa(1)$? By
Proposition~\ref{kc:prop:osc} this amounts to uniform control of $\kappa(s)$ for $s<1$,
which we have not attempted.
\end{question}

\section{Products of several cycles}\label{kc:sec:several}

Let $r\ge2$, let $\sigma_1,\dots,\sigma_r$ be independent uniform $k$-cycles, and put
$\pi=\sigma_1\cdots\sigma_r$. For a nonempty $S\subseteq[r]$ let
$\mathrm{cell}_S=\{x:x\in\supp\sigma_i\iff i\in S\}$ and $c_S=|\mathrm{cell}_S|$; the
vector $c=(c_S)_S$ is the \emph{profile}, subject to $\sum_{S\ni i}c_S=k$ for every
$i$, and we write $u(c)=\sum_Sc_S=|U|$ where $U=\bigcup_i\supp\sigma_i$.

\begin{theorem}\label{kc:thm:several}
For every $n\ge k$:
\begin{enumerate}
\item[(i)] $\pi$ fixes $[n]\setminus U$ pointwise, and the law of $\pi|_U$ given the
profile depends only on $(k,r,c)$ and not on $n$; write $q^{(r)}_{k,c}$ for it;
\item[(ii)] $\PP[\text{profile}=c]=(n)_{u(c)}(k!)^r\big/\bigl(\prod_Sc_S!\,(n)_k^{\,r}\bigr)$,
and $\PP[\pi\in C_\rho]=\sum_c\PP[\text{profile}=c]\,q^{(r)}_{k,c}\bigl(\bar\rho\cup1^{u(c)-d}\bigr)$;
\item[(iii)] $(n)_k^{\,r-1}\,\PP[\pi\in C_\rho]$ is a polynomial in $n$ of degree at
most $(r-1)k$, so that again there is no dependence on any residue class of $n$.
\end{enumerate}
\end{theorem}

\begin{proof}
(i) If $x\notin U$ then every $\sigma_i$ fixes $x$, hence so does $\pi$; the
independence of $n$ is the argument of Lemma~\ref{kc:lem:support}(ii) verbatim.

(ii) The number of $r$-tuples of $k$-subsets with profile $c$ is
$n!\big/\bigl(\prod_Sc_S!\,(n-u)!\bigr)=(n)_u\big/\prod_Sc_S!$, against
$\binom nk^r=\bigl((n)_k/k!\bigr)^r$ in all; the second display is the law of total
probability.

(iii) Since $\supp\sigma_1\subseteq U$ we have $u\ge k$, so
$(n)_u=(n)_k(n-k)_{u-k}$ and the weight equals
$\frac{(k!)^r}{\prod_Sc_S!}(n-k)_{u-k}\big/(n)_k^{\,r-1}$, with $u-k\le(r-1)k$. The
set of profiles and the constants $q^{(r)}_{k,c}$ do not involve $n$.
\end{proof}

The sign obstruction again decouples, since $\eps(\pi)=(-1)^{r(k-1)}$ does not involve
$n$. The denominator $(n)_k^{\,r-1}$ is attained in the cases we have computed; for
instance for $r=3$ and $k=3$ one has
$\PP[\bar\rho=(3)]=9(n^3+15n^2-97n+132)\big/(n)_3^{\,2}$.

There is also a route which avoids enumerating the $2^r-1$ cells.

\begin{proposition}\label{kc:prop:operator}
Each $\pi_j=\sigma_1\cdots\sigma_j$ is conjugation-invariant. Hence, conditionally on its
cycle type, the permutation $\pi_{j-1}$ is uniform on its class, and the law of
$\type(\pi_j)$ is obtained from that of $\type(\pi_{j-1})$ by a single linear
operator, namely multiplication by the class of $k$-cycles in the centre of
$\Q[\Sym_n]$, acting on the finite-dimensional space spanned by the reduced types of
size at most $jk$. The law for $r$ factors is therefore $r-1$ applications of a
fixed operator.
\end{proposition}

\begin{proof}
A product of independent conjugation-invariant random permutations is
conjugation-invariant, by the argument of Lemma~\ref{kc:lem:conj}, and $\sigma_j$ is
independent of $\pi_{j-1}$. The law of $\type(\pi_j)$ is then the convolution in the
class algebra of the law of $\type(\pi_{j-1})$ with the class $\cC_k$, which is linear
in the first argument; only reduced types of size at most $jk$ occur, since
$|\supp\pi_j|\le jk$.
\end{proof}

\begin{remark}\label{kc:rem:hypergraph}
The localisation of \S\ref{kc:sec:local} does not survive in the same form for
$r\ge3$: there is no single overlap set playing the role of $I$, as one sees by
taking the supports pairwise disjoint, when every overlap is empty while $\pi$ has
$r$ cycles. What governs the local law is instead the connectivity and genus of the
overlap hypergraph, in the manner familiar from the theory of constellations; a
profile in which some $\supp\sigma_i$ is disjoint from the others can never give a
single cycle, while profiles whose overlaps form a tree of single points give a
single cycle with probability $1$.
\end{remark}

\subsection*{Computations}
All statements were also checked in exact rational arithmetic. For Part~1:
Theorem~\ref{thm:main} against direct enumeration of $\Cyc_n^2$ for $n\le6$ and
against Lemma~\ref{lem:expform} for all compositions with $k\le8$ and
$k\le n\le k+8$; the residue formulas, Theorems~\ref{thm:linear},
\ref{thm:sumrules}, \ref{thm:lattice} and \ref{thm:resrec} for all partitions with
$k\le14$; and \eqref{eq:spin} and Corollary~\ref{cor:weak} against enumeration for
$n\le7$.
For Part~2, against direct enumeration of pairs of $k$-cycles:
Theorems~\ref{kc:thm:local} and~\ref{kc:thm:main} for all cycle types with
$k\le n\le7$, and with $n=8$ and $k\le5$; Theorem~\ref{kc:thm:marked} and
Lemma~\ref{kc:lem:unif} for all set partitions with $K\le4$, $k\le4$ and $n\le7$; Theorem~\ref{kc:thm:twopoint} and Theorem~\ref{kc:thm:c1}
for $n\le8$ and $n\le7$ respectively; Example~\ref{kc:ex:k34} for $n\le8$; and the
example after Theorem~\ref{kc:thm:several} for $n\le7$. In addition,
\eqref{kc:eq:main} was compared with its two-term form \eqref{kc:eq:Tm2}, with
\eqref{kc:eq:fast} and with Proposition~\ref{kc:prop:first} for all $\nu$ with
$k\le8$, together with Corollaries~\ref{kc:cor:sign}, \ref{kc:cor:zagier},
\ref{kc:cor:onecycle} and~\ref{kc:cor:families}(ii); Examples~\ref{kc:ex:k34},
\ref{kc:ex:F} and~\ref{kc:ex:gk}, Theorem~\ref{kc:thm:c1} and
Proposition~\ref{kc:prop:osc} were compared with the general formulas for all $n$
up to at least $15$; and the three expressions in Theorem~\ref{kc:thm:kernel} were compared
for $n<30$. The code is available as an ancillary file.

\end{document}